\documentclass[12pt]{article}
\usepackage{amsmath}
\usepackage{graphicx,psfrag}
\usepackage{enumerate}
\usepackage{natbib}
\usepackage{amssymb}
\usepackage[colorlinks,linkcolor=red,citecolor=blue,urlcolor=blue,filecolor=blue]{hyperref}
\usepackage{mathrsfs}
\usepackage{amsfonts,anysize,amsmath,indentfirst,geometry,xcolor}
\usepackage{bm}
\usepackage{amsthm}
\usepackage{multirow}
\usepackage{booktabs}
\usepackage{chngpage}
\usepackage{array}
\usepackage{rotating}
\usepackage{setspace}
\usepackage{graphicx}
\usepackage[ruled]{algorithm2e}
\DontPrintSemicolon
\usepackage{epsfig}
\usepackage{amsbsy}
\usepackage{tikz}
\usetikzlibrary{positioning}

\newtheorem{remark}{\underline{\bf Remark}}

\def\T{{\mathrm{\scriptscriptstyle T}}}

\def\boxit#1{\vbox{\hrule\hbox{\vrule\kern6pt\vbox{\kern6pt#1\kern6pt}\kern6pt\vrule}\hrule}}
\def\bqe{\begin{eqnarray}}
\def\eqe{\end{eqnarray}}

\newtheorem{theorem}{Theorem}
\newcommand{\blind}{0}
\makeatletter
\def\NAT@sep{,}
\makeatother
\begin{document}
\doublespacing
\def\spacingset#1{\renewcommand{\baselinestretch}%
{#1}\small\normalsize} \spacingset{1}
%%%%%%%%%%%%%%%%%%%%%%%%%%%%%%%%%%%%%%%%%%%%%%%%%%%%%%%%%%%%%%%%%%%%%%%%%%%%%%
\if0\blind
{
  \title{\bf Distributed Empirical Likelihood Inference for Convoluted Rank Regression}
  \author{ Jing Lv \thanks{Corresponding author, email: lvjing@swu.edu.cn}\\
   School of Mathematics and Statistics,\\
    Southwest University, Chongqing, China\\
    }
  \maketitle
} \fi
%\bigskip
\begin{abstract}
\spacingset{2}

Massive datasets are often stored across heterogeneous machines with unequal sample sizes, and heavy-tailed errors or outliers make likelihood-based inference unreliable. We propose a distributed jackknife convoluted rank-based empirical likelihood (DCREL) method for massive data. Convolution smoothing of the rank loss yields a smooth objective, and jackknife pseudo-values enable empirical likelihood inference without estimating the error density or the sandwich covariance. A multi-round distributed algorithm computes the Lagrange multiplier by exchanging only low-dimensional summaries, so raw observations never leave the machines. Under regularity and bounded-heterogeneity conditions, we establish geometric contraction of the multiplier, asymptotic normality of the coefficient estimator, and chi-square limits for the full and profile empirical likelihood ratios, with logarithmically many communication rounds. Simulation studies show that DCREL attains the nominal coverage with shorter intervals and smaller mean squared errors than its competitors under heterogeneous machines. In an application to 108,185 mortgage loans from 248 lending institutions in New Jersey, it yields the shortest confidence intervals and identifies significant effects of the loan amount, income, loan-to-value and debt-to-income ratios on interest rates that are consistent with mortgage risk pricing.

\end{abstract}
%\noindent%
\\
\spacingset{2}

\section{Introduction}\label{sec:intro}

Massive datasets are often stored across multiple machines, where direct pooling is infeasible because of storage or memory limits. Distributed learning splits the data into blocks stored on interconnected machines, which compute local results and aggregate them through limited communication. The divide-and-conquer (DC) approach, which computes local estimators and combines them in one round, was developed for mean regression by \cite{FLC07} and analyzed theoretically by \cite{ZDW13}, and has been extended to quantile regression \citep{CLZ19} and many other settings \citep{CLW17,BDS19,CZ20,CLZ22}. Since a simple average of local estimators may lose efficiency when samples across machines are heterogeneous, \citet{ZLW21} proposed a weighted average that is as efficient as the global estimator, while \citet{JLY19} developed a communication-efficient surrogate likelihood framework and \citet{Chao2025} proposed a pilot estimation strategy for non-randomly distributed data with diverging covariates. These developments show that statistically efficient distributed inference is attainable with low-dimensional communication, which motivates our distributed design.

Heavy-tailed errors and response outliers pose an additional challenge. Rank regression provides a robust alternative to least squares: it can attain arbitrarily high asymptotic relative efficiency under heavy-tailed errors and maintains a lower bound of 86.4\% for symmetric errors with finite Fisher information \citep{WPBLW20,ZWZ24,Cai2025}. Rank-based methods have been extended to variable selection for longitudinal data \citep{FuWang2018} and to screening and model averaging with ultrahigh-dimensional covariates \citep{Jiang2025}. Because the rank loss is non-smooth, \citet{ZWZ24} proposed convoluted rank regression, which smooths the loss by kernel convolution while preserving the rank-based construction.

Empirical likelihood (EL), proposed by \citet{Owen1988,Owen1990,Owen1991}, incorporates estimating equations without specifying a parametric error distribution and calibrates likelihood-ratio regions without estimating a sandwich covariance. Its regions are self-normalized, data-driven, transformation-respecting and range-preserving \citep{LXZZ2023,WDS2025,chen2026}. Extensions include variable selection via a Gaussian pseudo-likelihood \citep{XZF2019}, robust penalized EL for high-dimensional longitudinal data \citep{FHL2023}, and rank-estimating-equation EL \citep{YLL2021}. The jackknife EL of \citet{JYZ2009} converts U-statistic-type estimating equations into pseudo-values and establishes a Wilks theorem, which suits rank regression because the convoluted rank score is a U-statistic. Distributed EL methods build on aggregated local summaries without transferring individual observations \citep{ZSS2023,WDS2025}. However, the convoluted rank regression of \citet{ZWZ24} focuses primarily on estimation, whereas \citet{Cai2025} developed high-dimensional inference via debiasing, Gaussian approximation and bootstrap calibration. Likelihood-ratio inference for a fixed-dimensional common coefficient vector from within-machine pairwise information remains open: the dependence among pairwise scores prevents treating them as independent contributions, and the multiplier approximation must be accurate enough for calibration when machine sizes are unequal.

This article develops a distributed jackknife convoluted rank-based empirical likelihood (DCREL) method for convoluted rank regression and makes three main contributions. First, we construct the empirical likelihood from within-machine rank scores by combining local jackknife pseudo-values with sample-size-weighted aggregation. This construction avoids cross-machine pair formation and allows machine-specific covariate and error distributions under a common regression coefficient. Second, we design communication-efficient distributed algorithms. Gradient-corrected local dual objectives are used to update the multiplier, local scores and Jacobians are aggregated to estimate the coefficient vector by Newton's method, and multiplier and nuisance-coefficient updates are alternated for profiling. These procedures exchange only low-dimensional summaries and never transfer raw observations. Third, under the stated regularity and bounded-heterogeneity conditions, we establish geometric contraction of the multiplier, asymptotic normality of the coefficient estimator with a mixture sandwich covariance, and chi-square limits for the full and profile empirical likelihood ratios. With zero initialization, logarithmically many multiplier rounds suffice to make the multiplier approximation error negligible on the root-$N$ scale, which specifies a communication budget sufficient for first-order likelihood-ratio inference, and the calibration requires neither error-density nor sandwich-covariance estimation.

The rest of the article is organized as follows. Section 2 develops convoluted rank regression and the proposed empirical likelihood procedures and theory. Section 3 presents statistical inference, including Wilks limits and profiling. Section 4 reports simulation studies, Section 5 applies the method to mortgage data, and Section 6 concludes with directions for future research. Detailed proofs are in the supplementary material.

\section{Methodology}\label{sect.2}
\subsection{Convoluted Rank Regression}\label{sect.2.1}
Suppose that we have collected independent observations $\{\bm {\mathrm{x}}_i,\mathrm{y}_i\}_{i=1}^N$, which are generated from the linear regression model
\begin{align}\label{eq1}
\mathrm{y}_i=\bm {\mathrm{x}}_i^{\mathrm{T}}\bm\beta^*+\epsilon_i,~~i=1,\cdots,N,
\end{align}
where $\bm{\beta}^* = \left(\beta_1^*, \cdots, \beta_p^*\right)^{\mathrm{T}}$ is a $p \times 1$ unknown regression coefficient vector and $\bm {\mathrm{x}}_i=\left({\mathrm{x}}_{i1},\cdots,{\mathrm{x}}_{ip}\right)^{\mathrm{T}}$ is a $p\times 1$ covariate vector.
Following \cite{WZ06,Lv2025}, we assume that the conditional median of the pairwise difference $\epsilon_{ii'}\triangleq \epsilon_i-\epsilon_{i'}$ given $\bm {\mathrm{x}}_{ii'}\triangleq \bm {\mathrm{x}}_i-\bm {\mathrm{x}}_{i'}$ is zero for any $i\neq i'$. Let $G(\cdot)$ and $g(\cdot)$ denote the cumulative distribution and probability density functions of $\epsilon_{ii'}$, respectively, where $g(\cdot)$ is bounded above by a finite positive constant \(c_f\).
Note that we dispense with the zero-mean assumption for the errors in \eqref{eq1}. Consequently, the intercept is absorbed into the error term and $\bm\beta^*$ contains slope coefficients only. Our goal herein is to consider conducting statistical inference
for $\bm\beta^*$ in the context of massive datasets.

Let $\mathcal{D}=\{(\bm {\mathrm{x}}_{i}, {\mathrm{y}}_{i}),i\in \mathcal{F}\}$ be the full samples, where $\mathcal{F} = \{1,\cdots,N\}$ is the set of indices of the full samples.
To achieve better robustness and effectiveness, one can estimate $\bm\beta^*$ by minimizing the rank loss function
\[\mathcal{L}\left(\bm\beta\right)=\frac{1}{N\left( N - 1 \right)}\sum_{i =1}^N\sum_{i' \neq i} {| \mathrm{y}_{ii'}-\bm {\mathrm{x}}_{ii'}^{\mathrm{T}}\bm\beta |}\]
where $\mathrm{y}_{ii'}=\mathrm{y}_{i}-\mathrm{y}_{i'}$ and $\bm {\mathrm{x}}_{ii'}=\bm {\mathrm{x}}_{i}-\bm {\mathrm{x}}_{i'}$.
Rank-based losses of this form underpin a range of robust procedures, including variable selection for longitudinal rank regression \citep{FuWang2018} and robust rank-based model averaging for ultrahigh-dimensional longitudinal data \citep{Jiang2025}.
However, the rank loss function $\mathcal{L}\left(\bm\beta\right)$ is highly non-smooth, yielding computational challenges in practice. To reduce the computation burden, \cite{ZWZ24} suggested to estimate $\bm\beta^*$ by minimizing the convoluted rank loss function \[\mathcal{L}_{h}\left(\bm\beta \right)=\frac{1}{N\left( N - 1 \right)}\sum_{i =1}^N\sum_{i' \neq i} {L_h\left(  \mathrm{y}_{ii'}-\bm {\mathrm{x}}_{ii'}^{\mathrm{T}}\bm\beta\right)},\]
where $L_h\left( u\right)=\frac{1}{h}\int_{ - \infty }^\infty  {\left| {u - v} \right|K\left( {\frac{v}{h}} \right)dv}$ with a kernel density function $K\left(\cdot\right)$ and a bandwidth $h>0$. Here, we assume the kernel $K(\cdot)$ is non-negative and symmetric on $\mathbb{R}$, with $\sup_{v\in\mathbb{R}}K(v)<\infty$, $\sup_{v\in\mathbb{R}}|K'(v)|<\infty$, and $\int_{\mathbb{R}}K(v)dv=1$ and $\int_{\mathbb{R}}|v|K(v)dv<\infty$. Furthermore, $\inf_{v\in[-1,1]}K(v)=k_0>0$, and $h$ is bounded below by a positive constant $c_h$.
Under the above assumptions, the convoluted rank loss function $\mathcal{L}_{h}\left(\cdot \right)$ is smooth and convex.

Note that under the assumption that the conditional median of
$\epsilon_{ii'}$ given $\bm{\mathrm x}_{ii'}$ is zero,
$\bm\beta^*$ is a minimizer of the population rank loss, that is,
$\bm\beta^*=\arg\min_{\bm\beta\in\mathbb R^p}
\mathbb E|\mathrm y_{ii'}-\bm{\mathrm x}_{ii'}^{\T}\bm\beta|$.
Further, we define the population parameter $\bm\beta_h^*$ as
a minimizer of the convoluted rank loss, i.e.,
$\bm\beta_h^*=\arg\min_{\bm\beta\in\mathbb R^p}
\mathbb E L_h(\mathrm y_{ii'}-\bm{\mathrm x}_{ii'}^{\T}\bm\beta)$.
An important conclusion established in Theorem~1 of
\citet{ZWZ24}, under its stated assumptions, is that
$\bm\beta_h^*=\bm\beta^*$ for any $h>0$, indicating that
convoluted smoothing does not incur bias at the population level.
Moreover, under the conditions of Theorem~3 of \citet{ZWZ24},
convoluted rank regression can perform arbitrarily close to
ordinary rank regression when $h$ is sufficiently small.
These results show that convoluted rank regression not only
addresses computational difficulties but also enjoys desirable
theoretical properties. Further details can be found in
\citet{ZWZ24}.

\subsection{Convoluted Rank-based Empirical Likelihood}\label{sect.2.2}

So far, however, \cite{ZWZ24} focuses on point estimation rather than statistical inference, and hence their approach cannot be directly used for inference.
Although \cite{Cai2025} recently developed inference for high-dimensional convoluted rank regression, their debiased Gaussian-approximation procedure requires explicit Hessian estimation and a costly multiplier bootstrap, and yields only symmetric intervals of pre-specified shape.
The empirical likelihood (EL), proposed by \cite{Owen1988,Owen1990,Owen1991}, is an attractive nonparametric alternative that requires no error-density or covariance-matrix estimation and imposes no prior constraints on confidence-region shape. Its regions are automatic, data-driven, transformation-respecting and range-preserving, see \cite{LXZZ2023,WDS2025,chen2026}.
Robust and penalized extensions further broaden its scope. \citet{XZF2019} combined empirical likelihood with a Gaussian pseudo-likelihood for variable selection in generalized estimating equations, and \citet{FHL2023} developed a robust penalized empirical likelihood that remains reliable under heavy-tailed and contaminated longitudinal data.

So far, discussion on EL for convoluted rank regression is rather limited.
Now, we propose a convoluted rank-based EL inference procedure for $\bm\beta$ in model \eqref{eq1}. Define
$\dot{L}_h\left( u\right)$ as the first derivative of $L_h\left( u\right)$. By a simple calculation, we have
$\dot{L}_h\left( u\right)\triangleq \partial{L}_h\left( u\right)/\partial u=\frac{2}{h}\int_{ - \infty }^u {K\left( {\frac{v}{h}} \right)dv}-1= 2F\left( u/h\right)-1$, where $F(t)=\int_{-\infty}^t K(v)\,dv$ is the kernel distribution function.
Minimizing $\mathcal{L}_{h}\left(\bm\beta\right)$ with respect to $\bm\beta$ is equivalent to solving $\mathcal U_h(\bm\beta)=\bm0$, where the rank score is
\begin{align*}
\mathcal{U}_{h}\left(\bm\beta\right)=&\frac{1}{N\left( N - 1 \right)}\sum_{i =1}^{N}\sum_{i' \neq i}{\dot{L}_h\left(  \mathrm{y}_{ii'}-\bm {\mathrm{x}}_{ii'}^{\mathrm{T}}\bm\beta\right)}\bm{\mathrm{x}}_{ii'}\\
=&\frac{1}{N\left( N - 1 \right)}\sum_{i =1}^{N}\sum_{i' \neq i}{ \left[2F\left( \left(\mathrm{y}_{ii'}-\bm {\mathrm{x}}_{ii'}^{\mathrm{T}}\bm\beta\right)/h\right)-1\right]}\bm{\mathrm{x}}_{ii'}.
\end{align*}

The straightforward application of the standard EL based on the U-statistic $\mathcal{U}_{h}$ involves many nonlinear constraints, resulting in a heavy computational burden, and thus is not
favorable. To overcome this issue, motivated by \cite{JYZ2009,LXZZ2023}, we propose a jackknife convoluted rank-based empirical likelihood (JCREL) to make inference for $\bm\beta$, which is very effective in handling a U-statistic. Let $\bm V_{i,h}\left(\bm\beta\right)=N\mathcal{U}_{h}\left(\bm\beta\right)-\left( N - 1 \right)\mathcal{U}_{h}^{(-i)}\left(\bm\beta\right)$ with $\mathcal{U}_{h}^{(-i)}\left(\bm\beta\right)=\frac{1}{\left( N - 1 \right)\left( N - 2 \right)}\sum\limits_{l =1,l\neq i}^{N}{\sum\limits_{l'\ne l,\,l'\ne i}^N}{ \left[2F\left( \left(\mathrm{y}_{ll'}-\bm {\mathrm{x}}_{ll'}^{\mathrm{T}}\bm\beta\right)/h\right)-1\right]}\bm{\mathrm{x}}_{ll'}$.
 Then, the JCREL function for $\bm\beta$ is defined as
\begin{align}\label{el}
{\mathrm {EL}}_h(\bm\beta) = \max\left\{ \prod_{i=1}^N  w_{i} \bigg| \sum_{i=1}^N w_{i} = 1, \sum_{i=1}^N  w_{i} \bm V_{i,h}(\bm\beta) = \bm 0, w_{i} \geq 0 \right\},
\end{align}
where $w_{i}$ is the empirical weight of the $i$-th observation.
Without the score constraint, the maximum of $\prod_i w_i$ is $N^{-N}$, attained at $w_i=N^{-1}$. Normalizing by this unconstrained maximum,
the empirical log likelihood ratio is
\begin{align}\label{elr}
{\mathrm {ELR}}_h(\bm\beta) =\max\left\{ \sum_{i=1}^N  \log (N w_{i}) \bigg| \sum_{i=1}^N w_{i} = 1, \sum_{i=1}^N w_{i} \bm V_{i,h}(\bm\beta) = \bm 0, w_{i} \geq 0 \right\}.
\end{align}

Using the Lagrange multiplier approach as in \cite{Owen1990}, the optimal $w_{i}$ solving \eqref{elr} for a given $\bm\beta$ is $w_{i}=N^{-1}\{1+\bm\lambda(\bm\beta)^{\T}\bm V_{i,h}(\bm\beta)\}^{-1}$, where the $p\times1$ Lagrange multiplier $\bm\lambda$ is the minimizer of
\begin{align}\label{A1}
g_h(\bm\lambda,\bm\beta)=-\frac{1}{N}\sum_{i=1}^N\log\!\left\{1+\bm\lambda^{\T}\bm V_{i,h}(\bm\beta)\right\}.
\end{align}
%\begin{align}\label{lag}
%\frac{1}{N}\sum_{i=1}^{N}\frac{\bm V_i(\bm\beta)}{1+\hat{\bm\lambda}(\bm\beta)^{\T}\bm V_i(\bm\beta)}=\bm 0.
%\end{align}
The profile log empirical likelihood ratio, which serves as the core statistic for inference, is then
\begin{align}\label{prof}
\ell_h(\bm\beta)=-2{\rm ELR}_h(\bm\beta)=2\sum_{i=1}^{N}\log\!\left\{1+\bm\lambda^{\T}\bm V_{i,h}(\bm\beta)\right\}.
\end{align}
We define the maximum JCREL estimator of $\bm\beta$ as
$\hat{\bm\beta}_h=\arg\min_{\bm\beta\in\mathbb R^p}\ell_h(\bm\beta)$.

\subsection{Distributed Convoluted Rank-based Empirical Likelihood}\label{sect.2.3}

Note that computing $\bm V_{i,h}(\bm\beta)$ in \eqref{prof} involves $N(N-1)$ pairwise differences. Consequently, applying the log empirical likelihood ratio to the full dataset for inference on $\bm\beta$ incurs a substantial computational burden, especially when $N$ is extremely large.
We now develop a communication-efficient distributed implementation that retains the chi-squared validity of empirical likelihood inference without pooling the subject-level data.
We partition the full index set into $K$ disjoint subsets $\{\mathcal F_k\}_{k=1}^{K}$ with $\mathcal F=\cup_{k=1}^{K}\mathcal F_k$, where the $k$-th local machine $\mathcal{M}_k$ stores the sub-sample $\mathcal D_k=\{(\bm{\mathrm{x}}_i,\mathrm{y}_i):i\in\mathcal F_k\}$ of size $n_k=|\mathcal F_k|\ge3$, with $N=\sum_{k=1}^K n_k$. Furthermore, we assume that there exists a central machine $\mathcal{M}_0$ containing no raw samples but capable of communicating with all local machines.

On the $k$-th local machine $\mathcal{M}_k$, define the local convoluted rank score using only the local data by
\begin{align}\label{CA1}
\mathcal U_{k,h}(\bm\beta)=\frac{1}{n_k(n_k-1)}\sum_{i\in\mathcal F_k}\sum_{i'\in\mathcal F_k,i'\neq i}\dot L_h\!\left(\mathrm y_{ii'}-\bm{\mathrm{x}}_{ii'}^{\T}\bm\beta\right)\bm{\mathrm{x}}_{ii'},
\end{align}
Let $\mathcal U_{k,h}^{(-i)}(\bm\beta)$ be the local score computed after deleting observation $i\in\mathcal F_k$. The local jackknife pseudo-values are
\begin{align}\label{C1}
\bm V_{ik,h}(\bm\beta)
=&n_k\mathcal U_{k,h}(\bm\beta)-(n_k-1)\mathcal U_{k,h}^{(-i)}(\bm\beta)\notag\\
=&\frac{2}{n_k-2}\sum_{\substack{i'\in\mathcal F_k,i'\neq i}}
\dot L_h\!\left(\mathrm y_{ii'}-\bm{\mathrm{x}}_{ii'}^{\T}\bm\beta\right)\bm{\mathrm{x}}_{ii'}
-\frac{n_k}{n_k-2}\mathcal U_{k,h}(\bm\beta).
\end{align}
Here, the second equality follows from symmetry of the pairwise score, and $n_k^{-1}\sum\limits_{i\in\mathcal F_k}\bm V_{ik,h}=\mathcal U_{k,h}$.

For a given $\bm\beta$, the local objective function for the $k$th machine is defined by
\[
g_{k,h}(\bm\lambda,\bm\beta)=-\frac{1}{n_k}\sum_{i\in\mathcal F_k}\log\!\left\{1+\bm\lambda^{\T}\bm V_{ik,h}(\bm\beta)\right\},~k=1,\cdots,K.
\]
Then, the local Lagrange multiplier is $\hat{\bm\lambda}_k=\arg\min\limits_{\bm\lambda}g_{k,h}(\bm\lambda,\bm\beta)$. For a given $\bm\beta$, we define $\hat{\bm \lambda}=\hat{\bm\lambda}(\bm\beta)$ as the root of the aggregated dual,
$\sum_{k=1}^{K}\frac{n_k}{N}\nabla g_{k,h}(\hat{\bm\lambda},\bm\beta)=\bm0$; this is the multiplier of the distributed statistic in \eqref{delr} and the target of Algorithm~\ref{alg1:del}.
A naive divide-and-conquer method for $\bm\lambda$ is to take the weighted average of the local multipliers, $\tilde{\bm\lambda}=\sum_{k=1}^{K}\frac{n_k}{N}\hat{\bm\lambda}_k$, where $n_k/N$ can be regarded as the weight for the $k$th machine. This one-shot average is computationally cheap. However, without suitable restrictions on the growth of $K$,
one-shot averaging need not approximate the aggregate-dual multiplier
$\hat{\bm\lambda}(\bm\beta)$
with error $o_p(N^{-1/2})$, which is needed for the likelihood-ratio
comparison below. We therefore develop a multi-round algorithm
that corrects the local objectives.

Given an initial estimator $\hat{\bm\lambda}^{(0)}$, using Taylor expansions of $g_h(\bm\lambda,\bm\beta)$ and $g_{k,h}(\bm\lambda,\bm\beta)$ at $\hat{\bm\lambda}^{(0)}$ gives
\begin{align}
g_h(\bm\lambda,\bm\beta)
&=g_h(\hat{\bm\lambda}^{(0)},\bm\beta)
+\nabla g_h(\hat{\bm\lambda}^{(0)},\bm\beta)^{\T}(\bm\lambda-\hat{\bm\lambda}^{(0)})
+R_h(\bm\lambda,\hat{\bm\lambda}^{(0)},\bm\beta)
\end{align}
and
\begin{align}\label{taylor:local}
g_{k,h}(\bm\lambda,\bm\beta)
&=g_{k,h}(\hat{\bm\lambda}^{(0)},\bm\beta)
+\nabla g_{k,h}(\hat{\bm\lambda}^{(0)},\bm\beta)^{\T}(\bm\lambda-\hat{\bm\lambda}^{(0)})
+R_{k,h}(\bm\lambda,\hat{\bm\lambda}^{(0)},\bm\beta),
\end{align}
where $\nabla g_h(\bm\lambda,\bm\beta)
=-\frac1N\sum\limits_{i=1}^{N}\frac{\bm V_{i,h}(\bm\beta)}{1+\bm\lambda^{\T}\bm V_{i,h}(\bm\beta)}$, $\nabla g_{k,h}(\bm\lambda,\bm\beta)
=-\frac1{n_k}\sum\limits_{i\in\mathcal F_k}\frac{\bm V_{ik,h}(\bm\beta)}{1+\bm\lambda^{\T}\bm V_{ik,h}(\bm\beta)}$,
$R_h(\bm\lambda,\hat{\bm\lambda}^{(0)},\bm\beta)
=\int_0^1(1-t)(\bm\lambda-\hat{\bm\lambda}^{(0)})^{\T}
\nabla^2g_h\!\left(\hat{\bm\lambda}^{(0)}
+t(\bm\lambda-\hat{\bm\lambda}^{(0)}),\bm\beta\right)
(\bm\lambda-\hat{\bm\lambda}^{(0)})\,dt$
and
$R_{k,h}(\bm\lambda,\hat{\bm\lambda}^{(0)},\bm\beta)
=\int_0^1(1-t)(\bm\lambda-\hat{\bm\lambda}^{(0)})^{\T}
\nabla^2g_{k,h}\!\left(\hat{\bm\lambda}^{(0)}
+t(\bm\lambda-\hat{\bm\lambda}^{(0)}),\bm\beta\right)
(\bm\lambda-\hat{\bm\lambda}^{(0)})\,dt$.

Motivated by \cite{JLY19}, we replace $\nabla g_{k,h}(\hat{\bm\lambda}^{(0)},\bm\beta)$ in \eqref{taylor:local} by $\nabla g_h(\hat{\bm\lambda}^{(0)},\bm\beta)$, which results in the ideal corrected local objective
\begin{align}\label{taylor:corrected}
\check g_{k,h}(\bm\lambda,\hat{\bm\lambda}^{(0)},\bm\beta)
=g_{k,h}(\hat{\bm\lambda}^{(0)},\bm\beta)
+\nabla g_h(\hat{\bm\lambda}^{(0)},\bm\beta)^{\T}(\bm\lambda-\hat{\bm\lambda}^{(0)})
+R_{k,h}(\bm\lambda,\hat{\bm\lambda}^{(0)},\bm\beta).
\end{align}
It is easy to see $R_{k,h}(\bm\lambda,\hat{\bm\lambda}^{(0)},\bm\beta)=g_{k,h}(\bm\lambda,\bm\beta)-g_{k,h}(\hat{\bm\lambda}^{(0)},\bm\beta)-\nabla g_{k,h}(\hat{\bm\lambda}^{(0)},\bm\beta)^{\T}(\bm\lambda-\hat{\bm\lambda}^{(0)})$ by \eqref{taylor:local}. Substituting $R_{k,h}(\bm\lambda,\hat{\bm\lambda}^{(0)},\bm\beta)$ into \eqref{taylor:corrected} and dropping the terms independent of $\bm\lambda$ leads to the ideal objective
$g_{k,h}(\bm\lambda,\bm\beta)
+\{\nabla g_h(\hat{\bm\lambda}^{(0)},\bm\beta)
-\nabla g_{k,h}(\hat{\bm\lambda}^{(0)},\bm\beta)\}^{\T}\bm\lambda$.
Evaluating the full-sample gradient $\nabla g_h(\hat{\bm\lambda}^{(0)},\bm\beta)$ requires the full-sample
pseudo-values $\bm V_{i,h}(\bm\beta)$, whose construction involves
pairs of observations stored on different machines.
These pseudo-values cannot be computed from local samples alone. Define $\bar\nabla g_h(\bm\lambda,\bm\beta)\triangleq \sum_{k=1}^K(n_k/N)\nabla g_{k,h}(\bm\lambda,\bm\beta)$.
To avoid additional communication for cross-machine pairwise
calculations, we use the weighted local gradient $\bar\nabla g_h(\hat{\bm\lambda}^{(0)},\bm\beta)$
 to replace $\nabla g_h(\hat{\bm\lambda}^{(0)},\bm\beta)$.
The weighted gradient is the exact gradient of the aggregated dual objective
$\bar g_h(\bm\lambda,\bm\beta)=\sum_{k=1}^K(n_k/N)g_{k,h}(\bm\lambda,\bm\beta)$,
which is the natural target in the distributed setting; it requires only
the local gradients and no cross-machine pairwise calculations.
We introduce the communication efficient surrogate objective function by
\begin{align}\label{CC1}
\bar g_{k,h}(\bm\lambda,\hat{\bm\lambda}^{(0)},\bm\beta)
=g_{k,h}(\bm\lambda,\bm\beta)+\left\{ \bar\nabla g_h(\hat{\bm\lambda}^{(0)},\bm\beta)
-\nabla g_{k,h}(\hat{\bm\lambda}^{(0)},\bm\beta)\right\}^{\T}\bm\lambda.
\end{align}
Thus, we approximate the aggregated dual objective $\bar g_h(\bm\lambda,\bm\beta)$ by the surrogate objective function $\bar g_{k,h}(\bm\lambda,\hat{\bm\lambda}^{(0)},\bm\beta)$, which ensures that the resulting Lagrange multiplier $\hat{\bm\lambda}^{(M)}$ produced by Algorithm \ref{alg1:del} is sufficiently close to the aggregate-dual multiplier $\hat{\bm\lambda}(\bm\beta)$ defined above.
We now summarize the multi-round distributed process in Algorithm \ref{alg1:del}.

\begin{algorithm}[H]
{\scriptsize
\caption{The multi-round distributed algorithm for the Lagrange multiplier.}
\label{alg1:del}
\KwIn{$\{\bm {\mathrm{x}}_i,\mathrm{y}_i\}_{i=1}^N$, $h$, $\bm\beta$, $\hat{\bm\lambda}^{(0)}$ and $M$.}
Set $m=0$.\\
\For{$m=0,1,\cdots,M-1$}{
\For{$k=1,\cdots,K $}{
Compute the local gradient
$\nabla g_{k,h}(\hat{\bm\lambda}^{(m)},\bm\beta)
=-\frac1{n_k}\sum\limits_{i\in\mathcal F_k}\frac{\bm V_{ik,h}(\bm\beta)}{1+(\hat{\bm\lambda}^{(m)})^{\T}\bm V_{ik,h}(\bm\beta)}$ on the $k$-th machine $\mathcal{M}_k$, where $\bm V_{ik,h}(\bm\beta)$ is given in \eqref{C1}, and then send it to the central machine $\mathcal{M}_0$.
}

Compute $\bar\nabla g_h(\hat{\bm\lambda}^{(m)},\bm\beta)=\sum\limits_{l=1}^{K}(n_l/N)
\nabla g_{l,h}(\hat{\bm\lambda}^{(m)},\bm\beta)$ on the central
machine $\mathcal M_0$, and broadcast this vector to all local machines.\\

\For{$k=1,\cdots,K $}{
Obtain $\bm\lambda_k^{(m+1)}
=\arg\min_{\bm\lambda}
\bar g_{k,h}(\bm\lambda,\hat{\bm\lambda}^{(m)},\bm\beta)$
using \eqref{CC1}, and send it to the central machine $\mathcal M_0$.
}

The central machine $\mathcal M_0$ computes $\hat{\bm\lambda}^{(m+1)}=\sum\limits_{k=1}^{K}\frac{n_k}{N}\bm\lambda_k^{(m+1)}$ and broadcasts it to the local machines $\mathcal{M}_1,\cdots,\mathcal{M}_K$.
}
\KwOut{$\hat{\bm\lambda}^{(M)}$.}
}
\end{algorithm}

\begin{figure}[t]
  \centering
  \includegraphics[width=\textwidth]{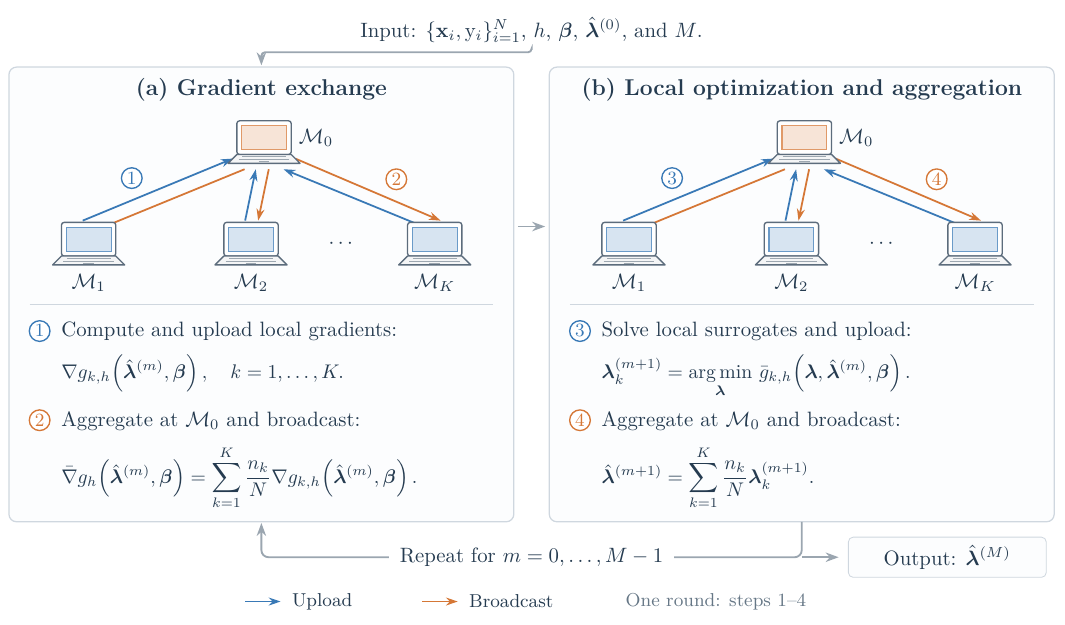}
  \caption{Communication workflow of Algorithm~\ref{alg1:del} for a fixed
  $\bm\beta$ and bandwidth $h$.
  (a) Each local machine uploads its gradient, and the central machine
  broadcasts the sample-size-weighted aggregate.
  (b) Each local machine minimizes its gradient-corrected surrogate and
  uploads the resulting multiplier. The central machine then broadcasts
  the weighted average of these local multipliers.
  Steps~1--4 are repeated for $M$ rounds to obtain
  $\hat{\bm\lambda}^{(M)}$.}
  \label{fig:algorithm1-workflow}
\end{figure}

Figure~\ref{fig:algorithm1-workflow} illustrates the two communication
stages in each round of Algorithm~\ref{alg1:del}.
For fixed $\bm\beta$ and $h$, the machine $\mathcal M_k$ first computes and
stores its local pseudo-values $\bm V_{ik,h}(\bm\beta)$,
$i\in\mathcal F_k$.
At round $m$, the workers evaluate their local gradients at the common
iterate $\hat{\bm\lambda}^{(m)}$ and send them to $\mathcal M_0$.
The central machine forms the weighted gradient
$\bar\nabla g_h(\hat{\bm\lambda}^{(m)},\bm\beta)$ using weights $n_k/N$
and broadcasts it to all workers.
Each worker then minimizes the surrogate
$\bar g_{k,h}(\bm\lambda,\hat{\bm\lambda}^{(m)},\bm\beta)$ in
\eqref{CC1} and uploads its local solution $\bm\lambda_k^{(m+1)}$.
The central machine computes
$\hat{\bm\lambda}^{(m+1)}
=\sum_{k=1}^{K}(n_k/N)\bm\lambda_k^{(m+1)}$
and broadcasts this common iterate for the next round.
Thus, each round contains two upload--broadcast exchanges of
$p$-dimensional vectors, with an aggregate communication volume of
$O(Kp)$ real numbers, or $O(MKp)$ over $M$ rounds.
Raw observations and pseudo-values are not transmitted, and any Hessian
calculations used to solve the local surrogate remain local.

In finite samples, the size-weighted average $\hat{\bm\lambda}^{(m+1)}$ need not lie inside the intersection of the local log-barrier domains $\{\bm\lambda:1+\bm\lambda^{\T}\bm V_{ik,h}(\bm\beta)>0,\ i\in\mathcal F_k\}$. The proof of Theorem~\ref{thm:multiplier} keeps every iterate inside a common neighborhood of the origin with probability tending to one, so this event is asymptotically negligible. In a numerical implementation, if the averaged multiplier leaves a machine's domain, the local solves of the next round are restarted from the feasible origin, or the averaging step is damped toward a feasible point; any unresolved event is recorded as a numerical failure rather than silently replaced.

Given the output
$\hat{\bm\lambda}^{(M)}$ in Algorithm \ref{alg1:del} for the specified $\bm\beta$, we define the distributed log empirical likelihood-ratio statistic by
\begin{align}\label{delr}
\ell_{D,h}(\bm\beta)=2\sum_{k=1}^{K}\sum_{i\in\mathcal F_k}\log\!\left\{1+(\hat{\bm\lambda}^{(M)})^{\T}\bm V_{ik,h}(\bm\beta)\right\}.
\end{align}
Then, the distributed empirical likelihood estimator is defined by
\begin{align}\label{delrE}
\hat{\bm\beta}_{D,h}=\arg\min_{\bm\beta\in\mathbb R^p}\ell_{D,h}(\bm\beta).
\end{align}

Under the conditions of Theorem~\ref{thm:point-estimation},
the global minimizer in \eqref{delrE} exists uniquely
with probability tending to one and solves
\begin{align}\label{delrEA}
\sum_{k=1}^K\frac{n_k}{N}\mathcal U_{k,h}(\bm\beta)=\bm0.
\end{align}
Indeed, $n_k^{-1}\sum_{i\in\mathcal F_k}
\bm V_{ik,h}(\bm\beta)=\mathcal U_{k,h}(\bm\beta)$.
At this root, zero initialization makes every multiplier
update zero, giving $\ell_{D,h}(\hat{\bm\beta}_{D,h})=0$.
The proof establishes local nonnegativity and uses the
global separation requirement in (C4) to exclude smaller
values outside that neighborhood. Thus the equivalence
with \eqref{delrEA} holds with probability tending to one
under these conditions.
Each worker computes
 the local Jacobian of its score,
\begin{equation}\label{eq:ci-score-jacobian}
\mathcal H_{k,h}(\bm\beta)
\triangleq\frac{\partial\mathcal U_{k,h}(\bm\beta)}
{\partial\bm\beta^{\T}}
=-\frac{2}{h n_k(n_k-1)}
\sum_{i\in\mathcal F_k}\sum_{\substack{i'\in\mathcal F_k\\i'\ne i}}
K\!\left(\frac{\mathrm y_{ii'}-\bm{\mathrm x}_{ii'}^{\T}\bm\beta}{h}
\right)\bm{\mathrm x}_{ii'}\bm{\mathrm x}_{ii'}^{\T},
\end{equation}
which is a direct weighted sum of outer products and involves
no inner iteration. It is evaluated once at every Newton step.
The aggregated Newton update is
\begin{equation}\label{eq:ci-newton}
\hat{\bm\beta}^{(t+1)}
=\hat{\bm\beta}^{(t)}
-\left.\left\{\sum_{k=1}^{K}\frac{n_k}{N}
\mathcal H_{k,h}(\bm\beta)\right\}^{-1}
\sum_{k=1}^{K}\frac{n_k}{N}\mathcal U_{k,h}(\bm\beta)
\right|_{\bm\beta=\hat{\bm\beta}^{(t)}} .
\end{equation}
Algorithm~\ref{alg:point} summarizes the corresponding
distributed implementation.

\begin{algorithm}[H]
{\scriptsize
\caption{Distributed Newton algorithm for obtaining $\hat{\bm\beta}_{D,h}$.}
\label{alg:point}
\KwIn{$\{\bm {\mathrm{x}}_i,\mathrm{y}_i\}_{i=1}^N$, $h$, $\hat{\bm\beta}^{(0)}$ and $\varsigma>0$ (e.g., $\min\{10^{-6},N^{-1}\}$).}

\For{$t=0,1,2,\ldots$}{
\For{$k=1,\ldots,K$}{
Compute $\mathcal U_{k,h}(\hat{\bm\beta}^{(t)})$ and
$\mathcal H_{k,h}(\hat{\bm\beta}^{(t)})$ given in \eqref{CA1} and
\eqref{eq:ci-score-jacobian} respectively, and send them to the central
machine $\mathcal M_0$.\\
}
The central machine $\mathcal M_0$ updates
$\hat{\bm\beta}^{(t+1)}$ by \eqref{eq:ci-newton}, and
broadcasts it to the local machines $\mathcal{M}_1,\cdots,\mathcal{M}_K$.\\
\If{$\|\hat{\bm\beta}^{(t+1)}-\hat{\bm\beta}^{(t)}\|_2\le\varsigma$}{
Set $\hat{\bm\beta}_{D,h}=\hat{\bm\beta}^{(t+1)}$ and stop.
}
}
\KwOut{$\hat{\bm\beta}_{D,h}$.}
}
\end{algorithm}

\subsection{Theoretical Properties}\label{sect.theory}

We impose the following conditions.

\begin{enumerate}[(C1)]
\item
Observations from different machines are independent. For each $k$, the sub-sample $\{(\bm{\mathrm x}_i,\mathrm y_i):i\in\mathcal F_k\}$ consists of i.i.d.\ draws from a machine-specific distribution $\mathbb P_k$ obeying $\mathrm y_i=\bm{\mathrm x}_i^{\T}\bm\beta^*+\epsilon_i$ with the \emph{same} coefficient vector $\bm\beta^*$ on every machine. The dimension $p$ and the bandwidth $h>0$ are fixed, and $\mathbb{P}(\|\bm{\mathrm x}_i\|_2\le B)=1$ on every machine for a common fixed $B<\infty$.

\item On each machine, the errors $\{\epsilon_i\}$ are independent of the design and, for any $i\ne j$, the pairwise difference $\epsilon_i-\epsilon_j$ is independent of $\bm{\mathrm x}_{ij}$ and symmetric about zero (the latter is automatic for i.i.d.\ errors by exchangeability, so no symmetry of the marginal error distribution is imposed). The kernel function $K(\cdot)$ is symmetric about zero. Moreover, there exist constants $c,C>0$ such that, uniformly in $k$, $c\,\bm I_p\preceq \bm H_k\preceq C\,\bm I_p,
\bm H_k\triangleq 4\operatorname{Var}_{k}\!\left[
\mathbb E_k\{\dot L_h(\epsilon_i-\epsilon_j)\bm{\mathrm x}_{ij}
\mid \bm{\mathrm x}_i,\mathrm y_i\}\right]$,
where $j$ denotes an independent copy of $i$ drawn from $\mathbb P_k$, and $\mathbb E_k,\operatorname{Var}_k$ denote expectation and variance under $\mathbb P_k$.

\item
The partition has prescribed sizes $n_k$ and is independent
of the data. Write $n=\min_k n_k$. Moreover,
$n\to\infty$, $\sup_N\max_k n_k/n<\infty$, and
$\log N/n\to0$.
\end{enumerate}

Condition (C1) requires the observations to be identically distributed only \emph{within} each machine: covariates, error scales, and sample sizes may all differ across machines, provided that all machines share the same regression coefficient $\bm\beta^*$. The pairwise scores and jackknife pseudo-values remain uniformly bounded without imposing any moment condition on the random error. The bounded-design assumption is stronger than the finite-moment assumptions in \citet{WDS2025}, but it enables the local Hessians to concentrate simultaneously across all machines. Condition (C2) ensures that, on every machine, the pairwise difference $\epsilon_i-\epsilon_j$ is symmetric about zero and independent of the design, so that each local rank score is exactly centered at $\bm\beta^*$; no symmetry of the marginal error density is required, because the difference of two i.i.d.\ errors is symmetric about zero by exchangeability, so skewed error distributions are also covered. The uniform positive definiteness of the projection covariance $\bm H_k$ is the within-machine version of the standard variance condition in jackknife empirical likelihood analysis \citep{LXZZ2023}. Condition (C3) requires a data-independent partition, so that the observations on each machine are i.i.d.\ draws from their own distribution $\mathbb P_k$. Unequal machine sizes are allowed as long as their ratios stay bounded, and $\log N=o(n)$ ensures that even the smallest machine has enough observations to control the Hessian deviations uniformly. The initial multiplier can be set to $\bm0$; the accuracy $\|\hat{\bm\lambda}^{(0)}-\hat{\bm\lambda}\|_2=O_p(N^{-1/2)}$ required by the analysis then holds automatically because $\hat{\bm\lambda}=O_p(N^{-1/2})$ by Lemma~2 of the supplementary material, so it is not imposed as a separate condition.

\begin{theorem}\label{thm:multiplier}

Under conditions (C1)--(C3) and (C5), evaluated at $\bm\beta=\bm\beta^*$, there exists a fixed constant $\bar\rho\in(\rho,1)$ such that
$\|\hat{\bm\lambda}^{(M)}-\hat{\bm\lambda}\|_2
=O_p\!\left(\bar\rho^{\,M} N^{-1/2}\right)$.
In particular, $\|\hat{\bm\lambda}^{(M)}-\hat{\bm\lambda}\|_2
=o_p(N^{-1/2})$ if
$M\ge\left\lceil
\frac{\log N}{\log(1/\bar\rho)}
\right\rceil+C_0$
for a sufficiently large fixed constant $C_0$.
\end{theorem}

\begin{remark}
Theorem~\ref{thm:multiplier} shows that the correction step of Algorithm~\ref{alg1:del} contracts geometrically toward the aggregate-dual multiplier $\hat{\bm\lambda}$, with a rate determined by the heterogeneity constant $\rho$ in condition (C5). When the machines share the same distribution, i.e. $\bm H_k=\bar{\bm H}$ for every $k$ and $\rho=0$, the linear part of the iteration map is of order $O_p(a_0+\delta_N)$ rather than the fixed $\rho$, and hence the effective contraction constant can be made arbitrarily small as $N$ grows (see the proof of Theorem~1 in the supplementary material). The round requirement is only logarithmic in $N$. This is the key theoretical basis of Theorem~\ref{thm:distributed-wilks}, because it guarantees that the multiplier error is negligible on the root-$N$ scale and hence that $\ell_{D,h}(\bm\beta^*)$ converges in distribution to the chi-squared distribution.
\end{remark}

To establish asymptotic distribution of $\hat{\bm\beta}_{D,h}$, we additionally impose the
following local identification and global separation condition, together with a bounded-heterogeneity condition needed by the multiplier algorithm.
\begin{enumerate}
\item[(C4)]
(i) $\bm J_h\triangleq \sum_{k=1}^{K}\frac{n_k}{N}\,\mathbb E_k\{(2/h)K((\epsilon_i-\epsilon_j)/h)
\bm{\mathrm x}_{ij}\bm{\mathrm x}_{ij}^{\T}\}$ satisfies
$\lambda_{\min}(\bm J_h)\ge c_1>0$ uniformly in $N$. (ii)
$\forall\delta>0$, $\exists c_\delta>0$ such that
$\mathbb P\!\left\{
\inf_{\|\bm\beta-\bm\beta^*\|_2\ge\delta}
\frac{\ell_{D,h}(\bm\beta)}{N}\ge c_\delta
\right\}\longrightarrow1$.
\item[(C5)]
The matrix $\bm H_k$ in (C2) satisfy, uniformly in $N$,
$\left\|\bm I_p-\sum_{k=1}^{K}\frac{n_k}{N}\bm H_k^{-1}\bar{\bm H}\right\|_2\le\rho<1$,
where $\bar{\bm H}=\sum_{k=1}^{K}\frac{n_k}{N}\bm H_k$, for a fixed constant $\rho$ independent of $N$ and $K$.
\end{enumerate}

The first requirement in (C4) gives positive local curvature
of the aggregated smoothed rank loss. Under (C2), $\bm J_h=(2/h)\sum_{k=1}^{K}\frac{n_k}{N}\,\mathbb E_k\{K((\epsilon_i-\epsilon_j)/h)\}\,\mathbb E_k(\bm{\mathrm x}_{ij}\bm{\mathrm x}_{ij}^{\T})$, so it is a design-identification condition on the mixture of the machine-specific designs. The second requirement is an additional global
separation assumption for the chosen finite-round criterion.
It permits the minimization over $\mathbb R^p$ in \eqref{delrE}
and is not implied by (C1)--(C3) or by a local Taylor expansion.
Without this extra requirement, the proof establishes the
point-estimation result only for the local minimizer.
Condition (C5) bounds the across-machine heterogeneity of the dual Hessians. The matrix $\sum_{k=1}^{K}\frac{n_k}{N}\bm H_k^{-1}\bar{\bm H}$ is the linearization of the correction map of Algorithm~\ref{alg1:del}, so (C5) guarantees that each round contracts toward $\hat{\bm\lambda}$. When all machines share the same distribution, $\bm H_k=\bar{\bm H}$ for every $k$, and (C5) holds with $\rho=0$.

\begin{samepage}
\begin{theorem}\label{thm:point-estimation}
Suppose (C1)--(C5) hold.
Then, if $M\ge\left\lceil
\frac{\log N}{\log(1/\bar\rho)}
\right\rceil+C_0$, we have
\[\sqrt N(\hat{\bm\beta}_{D,h}-\bm\beta^*)
\xrightarrow{d}\mathcal N_p(\bm0,
\bm J_h^{-1}\bm\Sigma_h\bm J_h^{-1})],\]
where $\bm J_h$ is defined in (C4)(i) and $\bm\Sigma_h
=\sum_{k=1}^{K}\frac{n_k}{N}\,4\operatorname{Var}_{k}\!\left[
\mathbb E_k\{\dot L_h(\epsilon_i-\epsilon_j)
\bm{\mathrm x}_{ij}\mid\bm{\mathrm x}_i,\mathrm y_i\}
\right]$.
\end{theorem}
\end{samepage}

\begin{remark}\label{rmk:point-estimation}
Theorem~\ref{thm:point-estimation} shows that the distributed estimator is root-$N$ consistent and asymptotically normal with a mixture sandwich covariance, in which each machine contributes its own curvature $\bm J_{k,h}$ and variance $\bm\Sigma_{k,h}$ through the sample-size weights $n_k/N$. When all machines share the same distribution, $\bm J_h$ and $\bm\Sigma_h$ reduce to the usual full-sample matrices. Normal-based tests and confidence regions can be constructed directly from this limiting distribution.
\end{remark}

% END added point-estimation theorem

\section{Statistical Inference}\label{sect.theoryB}

Section~2 was devoted to point estimation. It constructed the
distributed estimator $\hat{\bm\beta}_{D,h}$ and established its
asymptotic normality with a mixture sandwich covariance. A point estimate by itself, however, does not
convey the uncertainty needed to assess hypotheses or construct
confidence regions. In this section we therefore move from estimation
to inference. The normal limit in Theorem~\ref{thm:point-estimation}
can be used for Wald-type procedures, but this requires a consistent
estimator of the sandwich covariance
$\bm J_h^{-1}\bm\Sigma_h\bm J_h^{-1}$ and restricts the resulting
regions to an ellipsoidal shape. The empirical likelihood ratio, by
contrast, is self-normalized and supports Wilks-type inference without
estimating the covariance. We first prove the Wilks theorem for the
full parameter, and then derive the profile likelihood for inference
on a subvector, and use both to construct confidence regions.

\begin{theorem}\label{thm:distributed-wilks}
Suppose conditions (C1)--(C3) and (C5) hold, and let $\bar\rho$ be the constant
in Theorem~\ref{thm:multiplier}. If
$M\ge\left\lceil
\frac{\log N}{\log(1/\bar\rho)}
\right\rceil+C_0$
for a sufficiently large fixed constant $C_0$, then, as $N\to\infty$,
$\ell_{D,h}(\bm\beta^*)\xrightarrow{d}\chi_p^2$.
\end{theorem}

Theorem~\ref{thm:distributed-wilks} then shows that the
distributed statistic attains the $\chi_p^2$ Wilks limit using
only the local pseudo-values, without pooling raw data or estimating the mixture covariance matrix $\bm\Sigma_h$ or the error densities, and an asymptotic
$100(1-\alpha)\%$ confidence region for $\bm\beta^*$ is
$\mathcal C_{D,h}(1-\alpha)
=\{\bm\beta\in\mathbb R^p:
\ell_{D,h}(\bm\beta)\le\chi^2_{p,1-\alpha}\}$, where
$\chi^2_{p,1-\alpha}$ is the $(1-\alpha)$ quantile of $\chi_p^2$.

In practice, we might be interested in constructing statistical inference for
some components of $\bm\beta^*$. Write
$\bm\beta=(\bm\beta_1^{\T},\bm\beta_2^{\T})^{\T}$,
where $\bm\beta_1\in\mathbb R^q$,
$\bm\beta_2\in\mathbb R^{p-q}$ and $1\le q<p$.
Consider a hypothesis testing $H_0:\bm\beta_1^*=\bm\xi_0$, where $\bm\xi_0$ is a known $q\times 1$ vector.
For each candidate $\bm\xi\in\mathbb R^q$, define
$\tilde{\bm\beta}_{D,h,2}(\bm\xi)
=\arg\min\limits_{\bm\beta_2\in\mathbb R^{p-q}}
\ell_{D,h}(\bm\xi,\bm\beta_2)$.
 Define the distributed profile
log empirical likelihood-ratio statistic by
\begin{equation}\label{eq:distributed-profile}
\ell_{D,h}^{\mathrm{prof}}(\bm\xi)
=\inf_{\bm\beta_2\in\mathbb R^{p-q}}
\ell_{D,h}(\bm\xi,\bm\beta_2).
\end{equation}
Under zero initialization the unrestricted value is $\ell_{D,h}(\hat{\bm\beta}_{D,h})=o_p(1)$, so \eqref{eq:distributed-profile} is the restricted-minus-unrestricted profile likelihood ratio up to an additive $o_p(1)$ term; formally, since Algorithm~\ref{alg:point} returns $\hat{\bm\beta}_{D,h}$ as the root of the aggregated score equation $\bar{\mathcal U}_h(\bm\beta)=\bm0$ up to its numerical tolerance, the multiplier update from zero vanishes there.
Under $H_0$, condition (C4) and the local continuity proved
in the supplement ensure that the infimum is attained
with probability tending to one.

\begin{samepage}
\begin{theorem}\label{thm:distributed-profile}
Suppose conditions (C1)--(C4) and (C5) hold.
Consider the test $H_0:\bm\beta_1^*=\bm\xi_0$. If $M\ge\left\lceil
\frac{\log N}{\log(1/\bar\rho)}
\right\rceil+C_0$ for a sufficiently large fixed constant $C_0$, then the statistic in
\eqref{eq:distributed-profile} satisfies
$\ell_{D,h}^{\mathrm{prof}}(\bm\xi_0)
\xrightarrow{d}\chi_q^2$ as $N\to\infty$.
\end{theorem}
\end{samepage}

Thus an asymptotic $100(1-\alpha)\%$ confidence region for
$\bm\beta_1^*$ is constructed as $\mathcal C_{D,h,1}(1-\alpha)
=\left\{\bm\xi\in\mathbb R^q:
\ell_{D,h}^{\mathrm{prof}}(\bm\xi)
\le\chi^2_{q,1-\alpha}\right\}$.

For a fixed $\bm\xi$, the restricted minimum in
\eqref{eq:distributed-profile} cannot be reduced to a
rank-score equation. The constrained directions make the
multiplier nonzero, so the multiplier and the nuisance
coefficients must be solved jointly. At each iteration, the
multiplier at the full parameter is solved by
Algorithm~\ref{alg1:del} and held fixed, while the nuisance
coefficients $\bm\beta_2$ are updated by a Newton step.

Partition $\bm{\mathrm x}_{ij}$ conformably with
$\bm\beta=(\bm\beta_1^{\T},\bm\beta_2^{\T})^{\T}$ as
$\bm{\mathrm x}_{ij}=(\bm{\mathrm x}_{ij1}^{\T},
\bm{\mathrm x}_{ij2}^{\T})^{\T}$, and write
$r_{ij}=\mathrm y_{ij}
-\bm{\mathrm x}_{ij1}^{\T}\bm\xi_0
-\bm{\mathrm x}_{ij2}^{\T}\bm\beta_2$. Further,
we define $\bm g_{k,2}^{(t)}(\bm\xi_0,\bm\beta_2)\triangleq  2\sum_{i\in\mathcal F_k}\pi_{ik,h}(\bm\xi_0,\bm\beta_2)\bm a_{ik,h}(\bm\xi_0,\bm\beta_2)$ and $\bm H_{k,2}^{(t)}(\bm\xi_0,\bm\beta_2)
\triangleq 2\sum_{i\in\mathcal F_k}
\left\{\pi_{ik,h}(\bm\xi_0,\bm\beta_2)\mathbf B_{ik,h}(\bm\xi_0,\bm\beta_2)
-\pi_{ik,h}^{2}(\bm\xi_0,\bm\beta_2)\bm a_{ik,h}(\bm\xi_0,\bm\beta_2)\bm a_{ik,h}^{\T}(\bm\xi_0,\bm\beta_2)\right\}$,
where
$\pi_{ik,h}(\bm\xi_0,\bm\beta_2)
=\left\{1+(\hat{\bm\lambda}^{(M)})^{\T}
\bm V_{ik,h}(\bm\xi_0,\bm\beta_2)\right\}^{-1}$,
\begin{align*}
\bm a_{ik,h}(\bm\xi_0,\bm\beta_2)=&\frac{\partial\left\{(\hat{\bm\lambda}^{(M)})^{\T}
\bm V_{ik,h}(\bm\xi_0,\bm\beta_2)\right\}}
{\partial\bm\beta_2}\\
=&-\frac{4}{h(n_k-2)}
\sum_{j\in\mathcal F_k,j\ne i}
K(r_{ij}/h)\left\{(\hat{\bm\lambda}^{(M)})^{\T}
\bm{\mathrm x}_{ij}\right\}\bm{\mathrm x}_{ij2}\\
&+\frac{2}{h(n_k-2)(n_k-1)}
\sum_{l,j\in\mathcal F_k,j\ne l}
K(r_{lj}/h)\left\{(\hat{\bm\lambda}^{(M)})^{\T}
\bm{\mathrm x}_{lj}\right\}\bm{\mathrm x}_{lj2},\\
\mathbf B_{ik,h}(\bm\xi_0,\bm\beta_2)
=&\frac{\partial^2\left\{(\hat{\bm\lambda}^{(M)})^{\T}
\bm V_{ik,h}(\bm\xi_0,\bm\beta_2)\right\}}
{\partial\bm\beta_2\,\partial\bm\beta_2^{\T}}\\
=&\frac{4}{h^2(n_k-2)}
\sum_{j\in\mathcal F_k,j\ne i}
\dot K(r_{ij}/h)\left\{(\hat{\bm\lambda}^{(M)})^{\T}
\bm{\mathrm x}_{ij}\right\}
\bm{\mathrm x}_{ij2}\bm{\mathrm x}_{ij2}^{\T}\\
&-\frac{2}{h^2(n_k-2)(n_k-1)}
\sum_{l\in\mathcal F_k}\sum_{j\in\mathcal F_k,j\neq l}
\dot K(r_{lj}/h)\left\{(\hat{\bm\lambda}^{(M)})^{\T}
\bm{\mathrm x}_{lj}\right\}
\bm{\mathrm x}_{lj2}\bm{\mathrm x}_{lj2}^{\T}.
\end{align*}
The multiplier is refreshed by
Algorithm~\ref{alg1:del} at every iteration, and the complete
alternating procedure is summarized in
Algorithm~\ref{alg:3}.

\begin{algorithm}[H]
{\scriptsize
\setstretch{1.1}
\caption{Distributed nested Newton algorithm for the
restricted profile minimum.}
\label{alg:3}
\KwIn{$\{\bm {\mathrm{x}}_{i},\mathrm y_i\}_{i=1}^N$, $h$,
$\hat{\bm\beta}^{(0)}$, $M$, $\hat{\bm\lambda}^{(0)}=\bm0$,
$\bm\xi_0$ and $\varsigma>0$ (e.g., $\min\{10^{-6},N^{-1}\}$).}

Obtain $\hat{\bm\beta}_{D,h}\triangleq
(\hat{\bm\beta}_{D,h,1}^{\T},
\hat{\bm\beta}_{D,h,2}^{\T})^{\T}={\rm Algorithm}~\ref{alg:point}(\{\bm {\mathrm{x}}_i,\mathrm{y}_i\}_{i=1}^N,h,\hat{\bm\beta}^{(0)},\varsigma)$.\\
Set $\hat{\bm\beta}_2^{(0)}=\hat{\bm\beta}_{D,h,2}$ and
$\hat{\bm\beta}^{(0)}=(\bm\xi_0^{\T},
(\hat{\bm\beta}_2^{(0)})^{\T})^{\T}$.\\

\For{$t=0,1,2,\ldots$}{

Obtain the multiplier
$\hat{\bm\lambda}^{(t+1)}(M)
={\rm Algorithm}~\ref{alg1:del}
\big(\{\bm {\mathrm{x}}_{i},\mathrm y_i\}_{i=1}^N,
h,\hat{\bm\beta}^{(t)},\hat{\bm\lambda}^{(t)},M\big)$.\\

\For{$k=1,\ldots,K$}{
On the $k$th machine $\mathcal M_k$, compute $\bm g_{k,2}^{(t)}(\bm\xi_0,\hat{\bm\beta}_2^{(t)})$ and $\bm H_{k,2}^{(t)}(\bm\xi_0,\hat{\bm\beta}_2^{(t)})$ defined above, and send them to the central
machine $\mathcal M_0$.

}

The central machine $\mathcal M_0$ updates $\hat{\bm\beta}_2^{(t+1)}$ by a Newton iteration, i.e.
$\hat{\bm\beta}_2^{(t+1)}
=\hat{\bm\beta}_2^{(t)}
-\left\{\sum\limits_{k=1}^{K}\bm H_{k,2}^{(t)}\right\}^{-1}
\sum\limits_{k=1}^{K}\bm g_{k,2}^{(t)}$.\\

Set $\hat{\bm\beta}^{(t+1)}=(\bm\xi_0^{\T},
(\hat{\bm\beta}_2^{(t+1)})^{\T})^{\T}$, and broadcast it to the local machines $\mathcal{M}_1,\cdots,\mathcal{M}_K$.\\

\If{$\|\hat{\bm\beta}_2^{(t+1)}
-\hat{\bm\beta}_2^{(t)}\|_2\le\varsigma$}{
Set $\tilde{\bm\beta}_{D,h,2}(\bm\xi_0)
=\hat{\bm\beta}_2^{(t+1)}$ and stop.
}
}

\KwOut{$\tilde{\bm\beta}_{D,h,2}(\bm\xi_0)$ and
$\ell_{D,h}^{\mathrm{prof}}(\bm\xi_0)
=\ell_{D,h}(\bm\xi_0,\tilde{\bm\beta}_{D,h,2}(\bm\xi_0))$.}
}
\end{algorithm}

\begin{figure}[t]
  \centering
  \includegraphics[width=12.5cm]{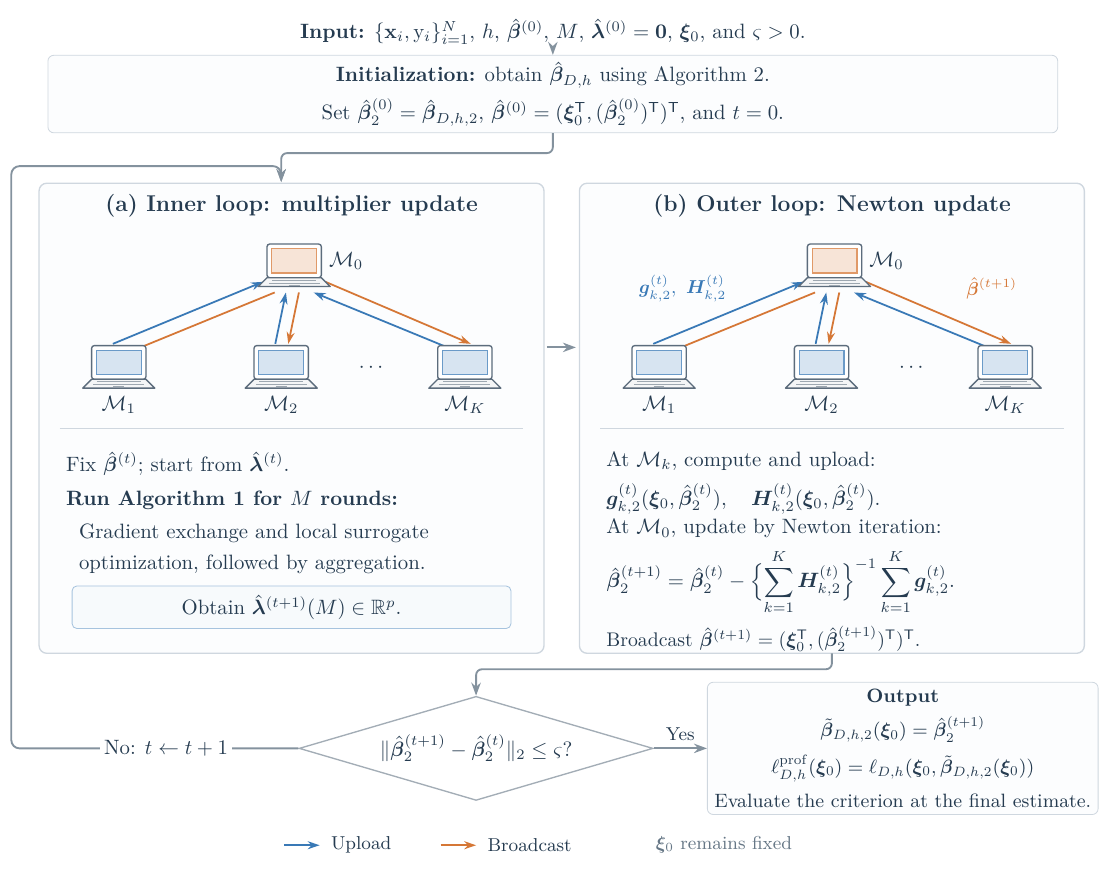}
  \caption{Distributed workflow of Algorithm~\ref{alg:3}:
  (a) multiplier update; (b) Newton update of $\bm\beta_2$.
  Blue and orange arrows indicate uploads and broadcasts, respectively.}
  \label{fig:algorithm3-workflow}
\end{figure}

\begin{remark}\label{rmk:alg3}
In each round of Algorithm~\ref{alg:3}, the multiplier is refreshed by the multi-round surrogate procedure of Algorithm~\ref{alg1:del}, after which the central machine performs a single Newton step for the nuisance coefficient using the aggregated summaries $\sum_{k=1}^{K}\bm g_{k,2}^{(t)}$ and $\sum_{k=1}^{K}\bm H_{k,2}^{(t)}$. Each machine therefore transmits only $O((p-q)^2)$ scalars per round, and the per-round communication cost is $O(K(p-q)^2)$, independent of the local sample sizes. The communication workflow is illustrated in Figure~\ref{fig:algorithm3-workflow}.
\end{remark}

\section{Simulation Studies}\label{sect.sim1}

This section reports a simulation study with two objectives: (i) a sensitivity analysis of the coverage probabilities and interval lengths with respect to the kernel function $K(\cdot)$ and the bandwidth $h$; and (ii) a comparison of the proposed distributed empirical likelihood with exist competitors such as \cite{Cai2025,chen2026}. To evaluate the performance across different approaches, we report the mean squared error (MSE), the coverage probability (CP) and the average length (AL) of the confidence
intervals. The number of Monte Carlo replications is set to $500$.
All numerical experiments are implemented in R software and run on a desktop equipped
with an Intel Core i7-14700 processor (2.10 GHz) and 32 GB of RAM. To substantially speed up the computation, the core routines, including the pairwise kernel evaluations and the multiplier updates, are written in C++ and called through Rcpp and RcppArmadillo, compiled with Rtools on Windows. Without Rtools, a pure-R implementation runs about 60 times slower.

\subsection{A Sensitivity Analysis}\label{sect.sim2}

The proposed procedure is governed by the choice of kernel $K(\cdot)$ and bandwidth $h$. Therefore, we need to examine
how sensitive they are to the two tuning choices. Our sensitivity study
covers four kernels, namely the Gaussian, Uniform, Logistic and
Epanechnikov kernels, over a grid of bandwidths
$h\in\{0.1,0.2,\ldots,1\}$. Specifically, four kernel functions are considered: the Gaussian kernel $K(u)=\frac{1}{\sqrt{2\pi}}\exp(-u^2/2)$, which gives $L_h(u)=2h\phi(u/h)-2u\Phi(-u/h)+u$, where $\phi$ and $\Phi$ denote the standard normal density and distribution functions, the uniform kernel $K(u)=\frac12\mathbb{I}(|u|\le 1)$, which gives $L_h(u)=\frac{u^2+h^2}{2h}\mathbb{I}(|u|\le h)+|u|\mathbb{I}(|u|>h)$, the logistic kernel $K(u)=\exp(-u)/(1+\exp(-u))^2$, which gives $L_h(u)=u+2h\log(1+\exp(-u/h))$, and the Epanechnikov kernel $K(u)=\frac34(1-u^2)\mathbb{I}(|u|\le 1)$, which gives $L_h(u)=h\big(\frac{3u^2}{4h^2}-\frac{u^4}{8h^4}+\frac38\big)\mathbb{I}(|u|\le h)+|u|\mathbb{I}(|u|>h)$.

\begin{figure}[t]
  \centering
  \begin{minipage}[t]{0.48\textwidth}
    \centering
    \includegraphics[width=\linewidth]{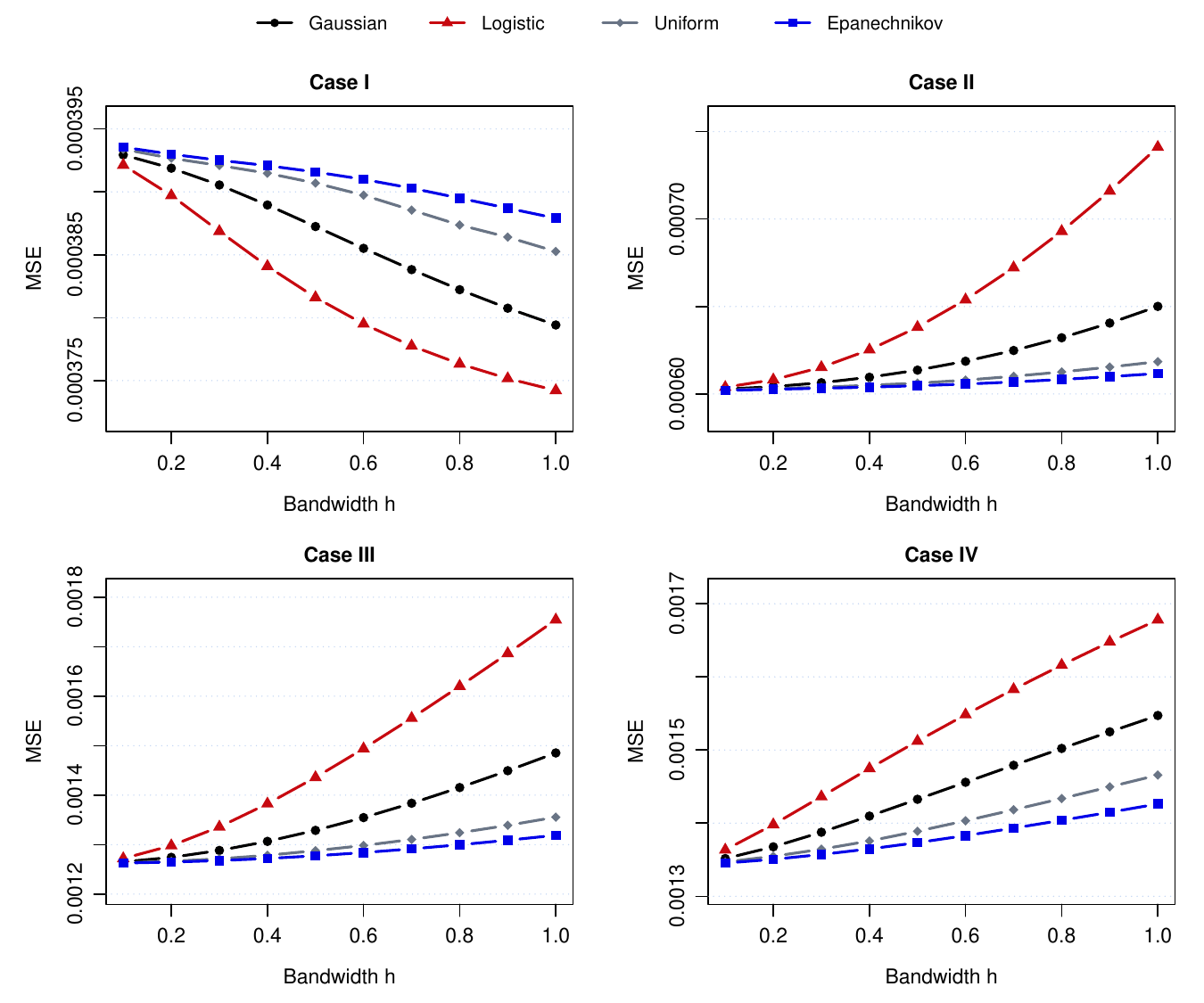}\\
    {\small (a) MSE}
  \end{minipage}
  \begin{minipage}[t]{0.48\textwidth}
    \centering
    \includegraphics[width=\linewidth]{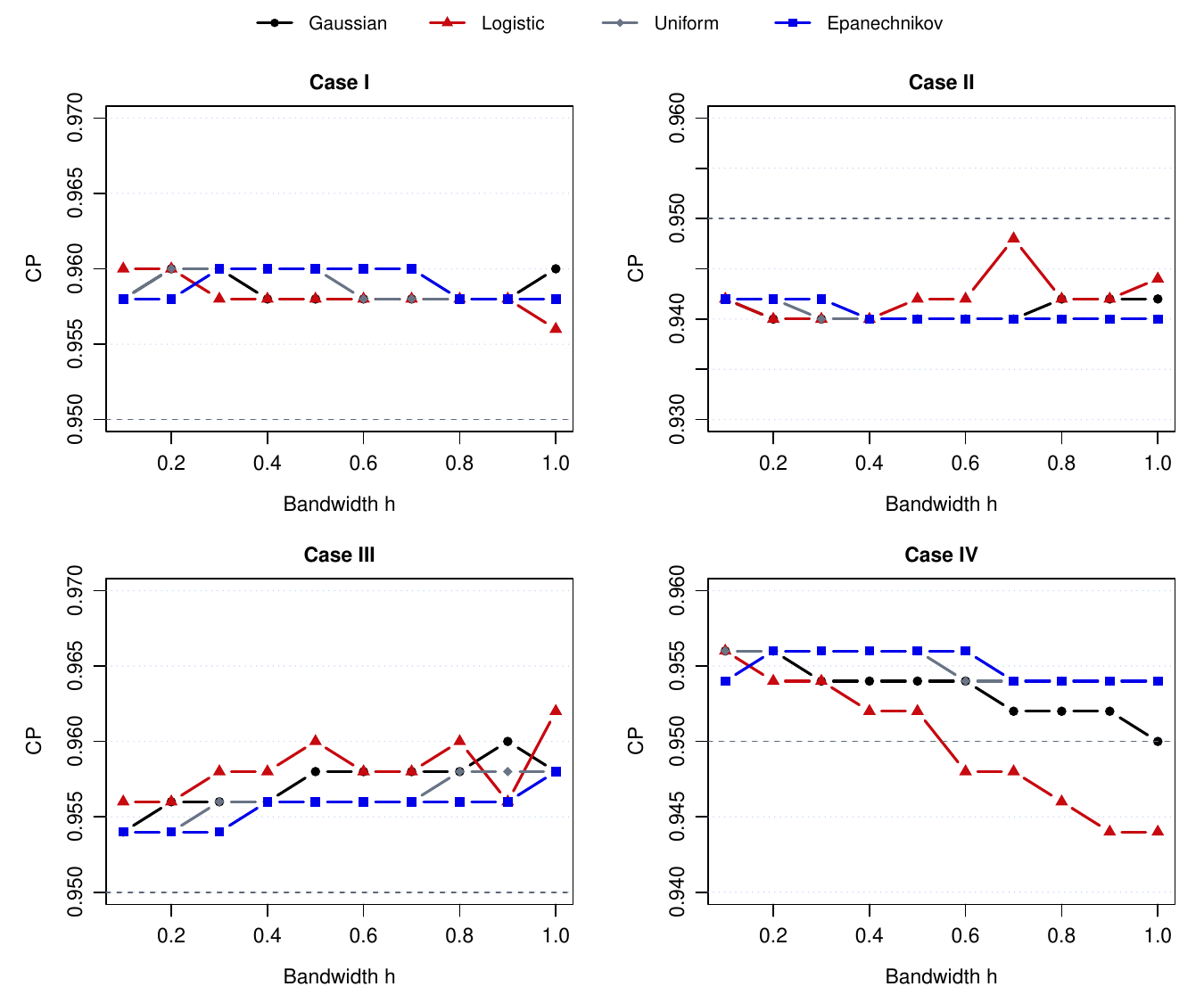}\\
      {\small (b) Coverage probability}
  \end{minipage}\hfill
  \begin{minipage}[t]{0.48\textwidth}
    \centering
    \includegraphics[width=\linewidth]{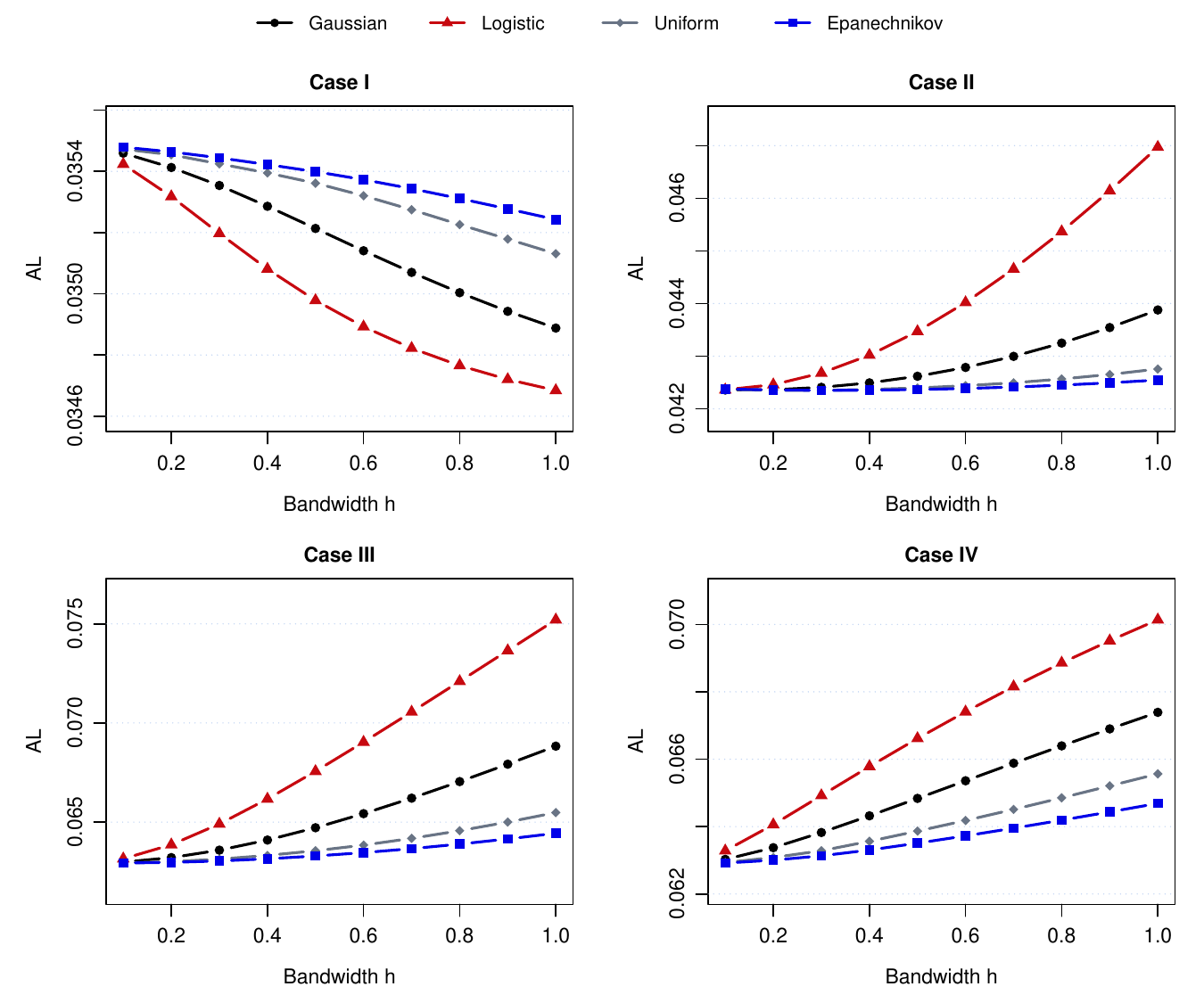}\\
       {\small (c) Average length}
  \end{minipage}
  \caption{Sensitivity to the bandwidth $h$ and the kernel function in
Example~1: (a) MSE of $\hat{\bm\beta}_{D,h}$;
(b) $\mathrm{CP}=\frac{1}{5R}\sum_{r=1}^{R}\sum_{j=1}^{5}\mathbb{I}\{\beta_j^*\in\mathrm{CI}_j^{(r)}\}$, where $\mathrm{CI}_j^{(r)}$ is the $95\%$ confidence interval of $\beta_j$ at the $r$th repetition for $r=1,\ldots, R$ and $j=1,\ldots, 5$; (c) $\mathrm{AL}=\frac{1}{5R}\sum_{r=1}^{R}\sum_{j=1}^{5}{\rm Length}(\mathrm{CI}_j^{(r)})$}.
  \label{fig:hk-sensitivity}
\end{figure}

Figure~\ref{fig:hk-sensitivity} summarizes the sensitivity of the proposed procedure to the kernel function and the bandwidth. Panel (a) shows that the MSE of $\hat{\bm\beta}_{D,h}$ varies little with $h$ and across the four kernels, although it increases and becomes slightly more kernel-dependent as the errors become heavier-tailed (e.g., from about $3.9\times10^{-4}$ in Case~I to $1.3\times10^{-3}$ in Case~IV). The coverage probabilities in panel (b) stay close to the nominal level $0.95$ over the entire grid for all kernels and all four cases, and the average interval lengths in panel (c) are likewise stable, e.g., around $0.035$ in Case~I and growing only from $0.063$ to $0.075$ with $h$ in the Cauchy Case~III. Thus the proposed procedure is insensitive to the choice of kernel and bandwidth, and we adopt the Epanechnikov kernel with $h=0.5$ in the following numerical studies.

\begin{figure}[t]
  \centering
  \begin{minipage}[t]{0.24\textwidth}
    \centering
    \includegraphics[width=\linewidth]{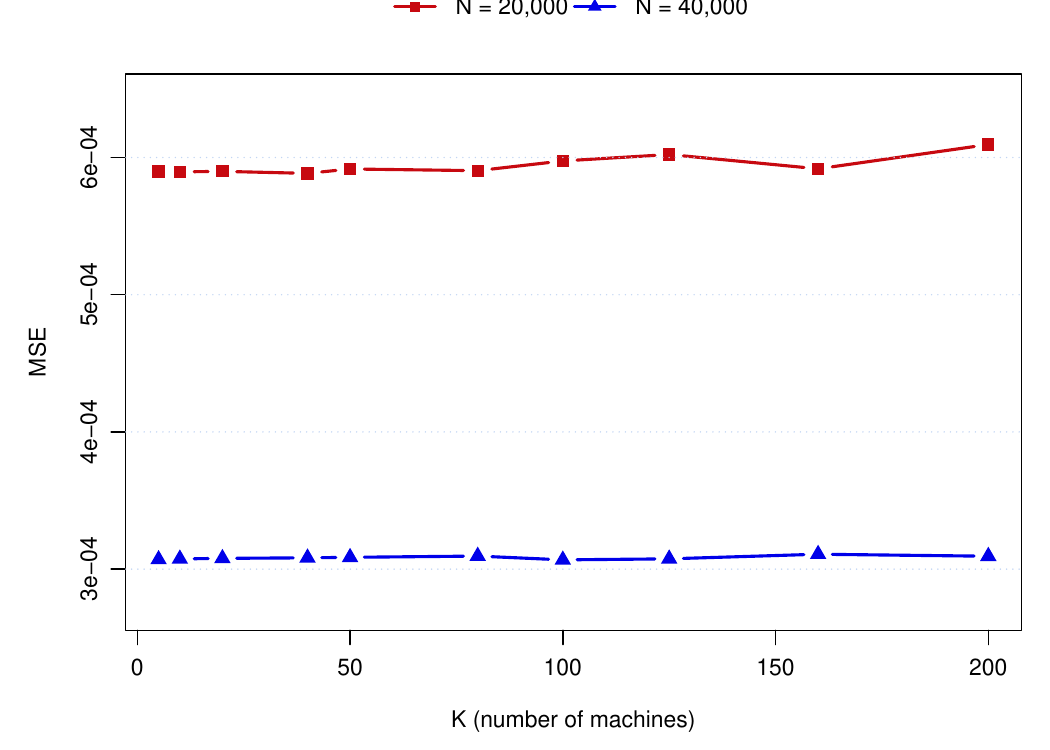}\\
    {\small (a) MSE}
  \end{minipage}\hfill
  \begin{minipage}[t]{0.24\textwidth}
    \centering
    \includegraphics[width=\linewidth]{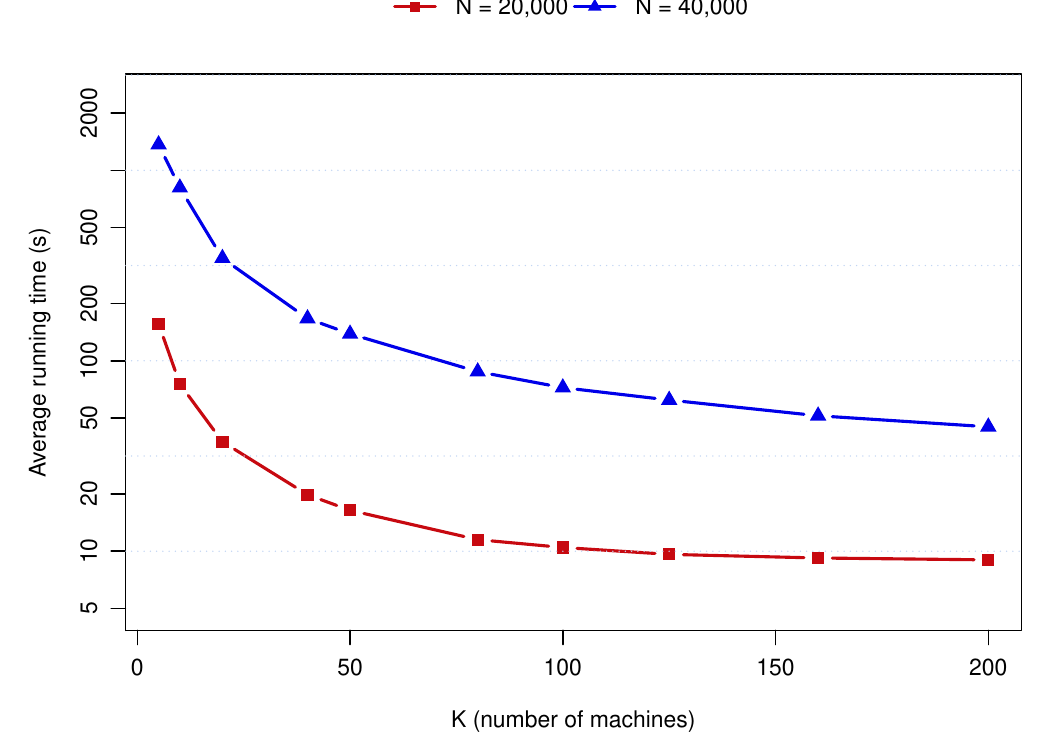}\\
    {\small (b) Average running time}
  \end{minipage}\hfill
  \begin{minipage}[t]{0.24\textwidth}
    \centering
    \includegraphics[width=\linewidth]{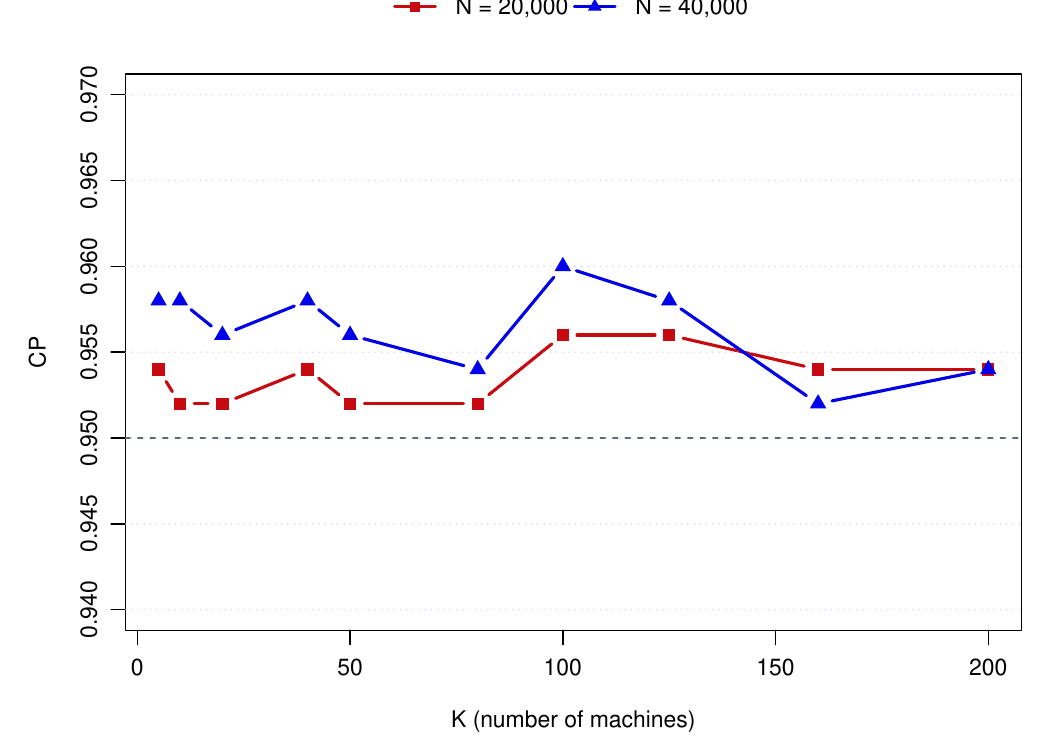}\\
    {\small (c) Coverage probability}
  \end{minipage}\hfill
  \begin{minipage}[t]{0.24\textwidth}
    \centering
    \includegraphics[width=\linewidth]{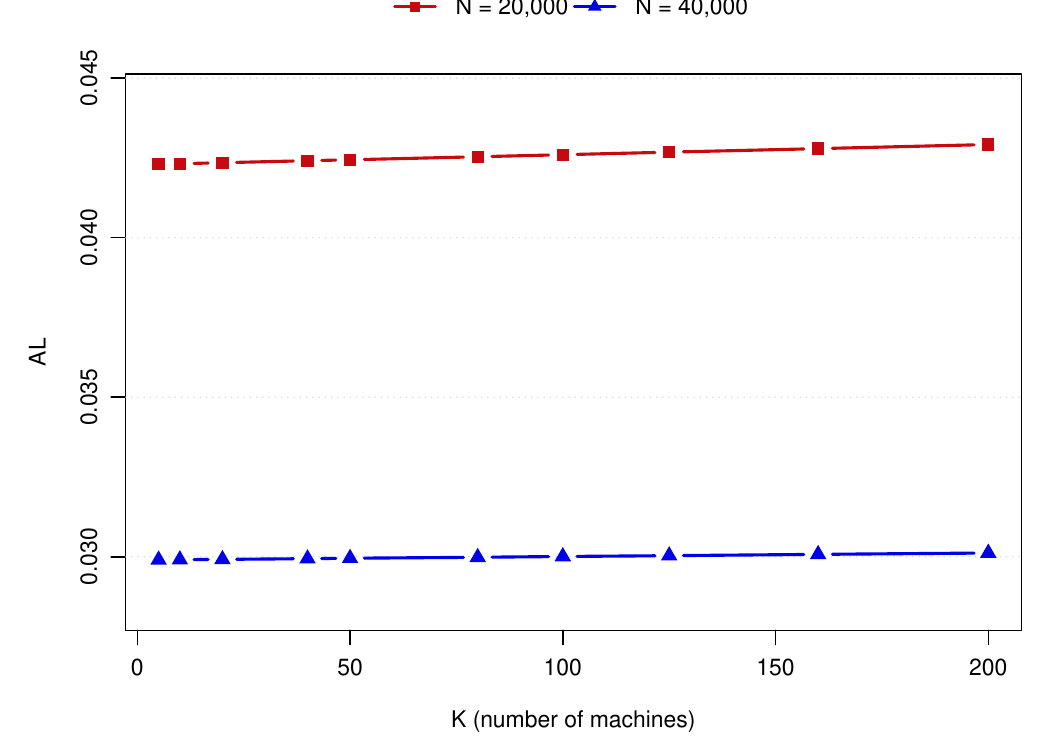}\\
    {\small (d) Average length}
  \end{minipage}
\caption{Sensitivity to the number of machines $K$ for Case~II in Example~1: (a) MSE of $\hat{\bm\beta}_{D,h}$;
(b) average running time (log scale); (c) $\mathrm{CP}=\frac{1}{5R}\sum_{r=1}^{R}\sum_{j=1}^{5}\mathbb{I}\{\beta_j^*\in\mathrm{CI}_j^{(r)}\}$, where $\mathrm{CI}_j^{(r)}$ is the $95\%$ confidence interval of $\beta_j$ at the $r$th repetition for $r=1,\ldots, R$ and $j=1,\ldots, 5$; (d) $\mathrm{AL}=\frac{1}{5R}\sum_{r=1}^{R}\sum_{j=1}^{5}{\rm Length}(\mathrm{CI}_j^{(r)})$.
}
  \label{fig:k-sensitivity}
\end{figure}

Next, we consider a sensitivity analysis for the number of machines $K$. We the data generate
the samples from Example~1 with Case~II (see Section \ref{sect.sim3}), and set $K\in\{5, 10, 20, 40, 50, 80, 100, 125, 160, 200\}$.
Figure~\ref{fig:k-sensitivity} reports the effect of the number of machines on the proposed procedure. Panel (a) shows the mean squared error of
$\hat{\bm\beta}_{D,h}$, which is essentially flat in $K$ and drops from about
$5.4\times10^{-4}$ to $2.7\times10^{-4}$ when $N$ is doubled, in agreement
with the root-$N$ rate. Panel (b) shows the average running time. Since each
machine only processes $n_k=N/K$ observations, the computation becomes much
faster as $K$ grows, e.g., from about $1366$ seconds at $K=5$ to $45$
seconds at $K=200$ when $N=40,000$. Panels (c) and (d) present the mean
marginal coverage probabilities and the average lengths of the $95\%$
confidence intervals, respectively. The coverage probabilities stay close to
the nominal level $0.95$ for all $K$ and both sample sizes, whereas the
interval lengths increase mildly with $K$ (from $0.0423$ to $0.0429$ when
$N=20,000$) and become shorter as $N$ increases (about $0.030$ when
$N=40,000$). In summary, distributing the data over more machines substantially reduces
the computational cost while inducing only a negligible loss of statistical
efficiency, so the proposed procedure is robust to the choice of $K$.

\subsection{Simulation Examples}\label{sect.sim3}

\textbf{Example 1} The samples are generated independently from the model \eqref{eq1}, where $\bm\beta^*=(1,1,0.5,-0.5,-0.5)^{\T}$ and $\bm{\mathrm{x}}_i\sim N_p(\bm0,\bm\Sigma)$ with $\Sigma_{jl}=0.5^{|j-l|}$. Thus, the samples across all machines are independent and identically distributed. We assume that the full sample is evenly distributed across $K$ local machines, so that each machine holds an equal local sample size of $n=n_k=N/K$. We take the total sample size to be $N=40,000$. To assess the robustness and effectiveness of the proposed method, following
\cite{Lv2025,Cai2025}, we consider four error distributions:
\begin{itemize}
\item Case I: the standard normal
distribution $N(0,1)$,

\item Case II: the contaminated normal distribution
$0.9N(0,1)+0.1N(0,10^2)$,

\item Case III: the standard Cauchy distribution,

\item Case IV: the chi-squared distribution with $3$ degrees of freedom.
\end{itemize}

We consider the following strategies to make a full comparison: (a) the proposed
distributed convoluted rank-based empirical likelihood, denoted by {\sf DCREL}; (b) the split sample mean empirical likelihood developed by \cite{chen2026}, denoted by {\sf SSMEL}; (c) the the debiased convoluted rank regression inference developed by \cite{Cai2025}, denoted by {\sf CRR}.

Table~\ref{tab:cp-al-five-components} reports the empirical coverage probabilities (CP) and average lengths (AL) of the $95\%$ confidence intervals for $\beta_1,\ldots,\beta_5$ and the MSE for $\bm\beta$. First, all methods have nearly the similar MSEs. Second, the DCREL and CRR procedures perform very similarly as their coverage probabilities are all close to the nominal level $0.95$ (between $0.936$ and $0.976$) and their interval lengths are almost identical (e.g., $231.4$ and $227.1$ for $\beta_1$ in Case~I). SSMEL with $K=100$ is also comparable, with coverage probabilities between $0.920$ and $0.966$, whereas SSMEL with $K=10$ clearly under-covers.
The poor behavior of SSMEL at $K=10$ is a finite-$K$ artifact of the
block-mean empirical likelihood. Its Wilks calibration requires $K$ to grow
with the sample size (Theorem~3.10 of \citet{chen2026}), so at $K=10$ and
$p=5$ the $\chi^2$ cut-off is too optimistic and the intervals are
systematically too short. Moreover, the $K$-unit likelihood requires the
origin to lie inside the convex hull of the block-mean scores, which fails
in about one half of the replications at $K=10$ and $p=5$ (Wendel's
theorem) and leaves the joint statistic undefined. This agrees with
Table~1 of \citet{chen2026}, where the coverage at $K=10$ is only $0.824$
but becomes accurate for $K\ge 50$, and explains why SSMEL performs
substantially better at $K=100$.

\begin{table}[htbp]
\centering
\caption{The coverage probabilities (CP), average lengths (AL) ($\times 10^{-4}$) of $95\%$ confidence intervals (regions) and MSEs ($\times 10^{-4}$) for $\bm\beta$ in Example 1.}
\label{tab:cp-al-five-components}
\scriptsize
\setlength{\tabcolsep}{4pt}
\resizebox{\textwidth}{!}{%
\begin{tabular}{ll cccccccccccc}
\toprule
\multirow{2}{*}{Error} &
\multirow{2}{*}{Method}
& \multicolumn{2}{c}{$\beta_1$}
& \multicolumn{2}{c}{$\beta_2$}
& \multicolumn{2}{c}{$\beta_3$}
& \multicolumn{2}{c}{$\beta_4$}
& \multicolumn{2}{c}{$\beta_5$}
& \multicolumn{2}{c}{$\bm\beta$}\\
\cmidrule(lr){3-4}\cmidrule(lr){5-6}\cmidrule(lr){7-8}
\cmidrule(lr){9-10}\cmidrule(lr){11-12}\cmidrule(lr){13-14}
& & CP & AL & CP & AL & CP & AL & CP & AL & CP & AL & CP&MSE\\
\midrule
\multirow{5}{*}{Case I}
& \textsf{DCREL}($K=10$) & 0.954 & 231.4 & 0.958 & 258.5 & 0.948 & 258.5 & 0.944 & 258.6 & 0.966 & 231.3 & 0.970 & 1.987 \\
& \textsf{DCREL}($K=100$) & 0.954 & 232.2 & 0.956 & 259.5 & 0.950 & 259.5 & 0.946 & 259.6 & 0.970 & 232.2 & 0.970 & 1.991 \\
& \textsf{SSMEL}($K=10$) & 0.734 & 142.3 & 0.718 & 158.9 & 0.712 & 155.2 & 0.718 & 158.3 & 0.770 & 142.4 & -- & 1.987 \\
& \textsf{SSMEL}($K=100$) & 0.942 & 226.7 & 0.948 & 253.3 & 0.932 & 252.7 & 0.920 & 252.6 & 0.966 & 226.9 & 0.944 & 1.991 \\
& \textsf{CRR}         & 0.948 & 227.1 & 0.948 & 256.1 & 0.936 & 255.2 & 0.948 & 255.8 & 0.966 & 228.7 & 0.958 & 1.985 \\
\cmidrule(lr){1-14}
\multirow{5}{*}{Case II}
& \textsf{DCREL}($K=10$) & 0.942 & 277.5 & 0.964 & 310.4 & 0.958 & 310.3 & 0.946 & 310.3 & 0.956 & 277.6 & 0.960 & 2.788 \\
& \textsf{DCREL}($K=100$) & 0.944 & 278.6 & 0.962 & 311.5 & 0.956 & 311.5 & 0.954 & 311.5 & 0.952 & 278.6 & 0.962 & 2.795 \\
& \textsf{SSMEL}($K=10$) & 0.752 & 172.2 & 0.740 & 193.2 & 0.746 & 192.0 & 0.728 & 189.4 & 0.738 & 170.0 & -- & 2.788 \\
& \textsf{SSMEL}($K=100$) & 0.934 & 272.4 & 0.956 & 304.8 & 0.952 & 304.1 & 0.936 & 302.1 & 0.942 & 272.2 & 0.930 & 2.795 \\
& \textsf{CRR}         & 0.942 & 274.4 & 0.968 & 306.1 & 0.958 & 306.4 & 0.944 & 306.1 & 0.956 & 274.3 & 0.948 & 2.788 \\
\cmidrule(lr){1-14}
\multirow{5}{*}{Case III}
& \textsf{DCREL}($K=10$) & 0.954 & 413.8 & 0.954 & 462.8 & 0.960 & 462.2 & 0.956 & 461.9 & 0.956 & 413.5 & 0.944 & 6.466 \\
& \textsf{DCREL}($K=100$) & 0.950 & 415.4 & 0.958 & 464.6 & 0.960 & 464.1 & 0.948 & 463.8 & 0.952 & 415.2 & 0.944 & 6.498 \\
& \textsf{SSMEL}($K=10$) & 0.724 & 263.0 & 0.750 & 291.4 & 0.732 & 287.4 & 0.740 & 287.5 & 0.716 & 259.6 & -- & 6.466 \\
& \textsf{SSMEL}($K=100$) & 0.944 & 405.9 & 0.950 & 451.5 & 0.944 & 452.6 & 0.948 & 455.6 & 0.940 & 406.0 & 0.932 & 6.498 \\
& \textsf{CRR}         & 0.948 & 408.7 & 0.956 & 458.3 & 0.956 & 456.3 & 0.952 & 456.3 & 0.948 & 408.2 & 0.954 & 6.463 \\
\cmidrule(lr){1-14}
\multirow{5}{*}{Case IV}
& \textsf{DCREL}($K=10$) & 0.956 & 415.3 & 0.974 & 464.5 & 0.948 & 464.3 & 0.960 & 464.5 & 0.952 & 415.4 & 0.954 & 6.390 \\
& \textsf{DCREL}($K=100$) & 0.956 & 417.0 & 0.976 & 466.3 & 0.950 & 466.2 & 0.964 & 466.4 & 0.948 & 417.0 & 0.960 & 6.418 \\
& \textsf{SSMEL}($K=10$) & 0.734 & 256.7 & 0.724 & 285.9 & 0.692 & 288.5 & 0.744 & 281.4 & 0.742 & 257.0 & -- & 6.390 \\
& \textsf{SSMEL}($K=100$) & 0.952 & 406.1 & 0.960 & 453.4 & 0.944 & 454.9 & 0.950 & 453.1 & 0.940 & 408.1 & 0.948 & 6.418 \\
& \textsf{CRR}         & 0.954 & 411.9 & 0.974 & 460.5 & 0.942 & 460.4 & 0.946 & 459.0 & 0.944 & 410.5 & 0.958 & 6.384 \\
\bottomrule
\end{tabular}}
{\footnotesize Note: The entry ``--'' for the joint coverage of \textsf{SSMEL}(K=10) appears because the $K$-unit empirical likelihood is undefined whenever the origin does not belong to the convex hull of the block-mean scores. For $K=10$ and $p=5$ this happens with probability about $0.5$ (Wendel's theorem), so the joint statistic fails in a non-negligible fraction of the replications, while the marginal entries remain available.}
\end{table}

\textbf{Example 2} To assess how well the proposed method adapts to structural
heterogeneity, we consider a setting in which both the local sample sizes and the
data distributions vary across machines. We set $K=200$, $400$ and $800$, which corresponds to total sample sizes of approximately $N\approx90{,}000$, $180{,}000$ and $360{,}000$, respectively. Example~2 involves much larger total sample sizes and many more machines, so that it examines the scalability of the proposed method under more severe across-machine heterogeneity. For each $k$, the local sample size $n_k$ is
drawn from a discrete uniform distribution on $\{300,\ldots,600\}$. On the
$k$th machine, the covariates are generated as
$\mathrm{x}_{ij}=(w_{ij}+t_k u_i)/(1+t_k)$ for $i=1,\cdots,n_k$ and
$j=1,\cdots,p$, where $w_{ij}$ and $u_i$ are independently drawn from
$\mathcal N(0,1)$. The proportionality parameter $t_k$ is drawn once for each
machine from $\mathrm{Uniform}(0.5,2)$, so that observations within the same
machine are identically distributed while the within-observation correlations
$\mathrm{Corr}(\mathrm{x}_{ij},\mathrm{x}_{i\ell})=t_k^{2}/(1+t_k^{2})$,
$j\ne\ell$, vary across machines between $0.2$ and $0.8$. The errors are
independent of the design and, across machines, drawn independently from a
machine-specific distribution: $\mathcal N(0,\sigma_k^2)$ with
$\sigma_k\sim\mathrm{Uniform}(1,5)$ in Case~V, and $ \mathrm{Laplace}(0,\varsigma_k) $
with $\varsigma_k\sim\mathrm{Uniform}(0.5,3)$ in Case~VI. The coefficient vector $\bm\beta$ is the
same as in Example~1. Thus, it is not hard to find that the samples across machines are independent but not
identically distributed while sharing the common $\bm\beta^*$, and the results are listed in Table~\ref{tab:ex2}.

\begin{table}[htbp]
\centering
\caption{The coverage probabilities (CP), average lengths (AL, $\times 10^{-4}$) of the $95\%$ confidence intervals (regions), MSEs ($\times 10^{-4}$) of $\bm\beta$, and running times (seconds) in Example 2.}
\label{tab:ex2}
\scriptsize
\setlength{\tabcolsep}{4pt}
\resizebox{\textwidth}{!}{%
\begin{tabular}{ll ccccccccccccc}
\toprule
\multirow{2}{*}{$K$} &
\multirow{2}{*}{Method}
& \multicolumn{2}{c}{$\beta_1$}
& \multicolumn{2}{c}{$\beta_2$}
& \multicolumn{2}{c}{$\beta_3$}
& \multicolumn{2}{c}{$\beta_4$}
& \multicolumn{2}{c}{$\beta_5$}
& \multicolumn{2}{c}{$\bm\beta$}
&\multirow{2}{*}{Time}\\
\cmidrule(lr){3-4}\cmidrule(lr){5-6}\cmidrule(lr){7-8}
\cmidrule(lr){9-10}\cmidrule(lr){11-12}\cmidrule(lr){13-14}
& & CP & AL & CP & AL & CP & AL & CP & AL & CP & AL & CP&MSE \\
\midrule
&&\multicolumn{12}{c}{Case V}\\
\multirow{3}{*}{200}
& \textsf{DCREL} & 0.966 & 647.5 & 0.958 & 647.6 & 0.960 & 647.1 & 0.948 & 647.6 & 0.954 & 647.4 & 0.946 & 13.603 & 44.9 \\
& \textsf{SSMEL} & 0.966 & 653.7 & 0.952 & 654.0 & 0.950 & 653.9 & 0.942 & 654.3 & 0.942 & 654.0 & 0.952 & 14.093 & 73.4 \\
& \textsf{CRR} & 0.970 & 730.8 & 0.950 & 728.4 & 0.956 & 727.1 & 0.952 & 729.0 & 0.936 & 729.0 & 0.950 & 17.449 & 5.3 \\
\multirow{3}{*}{400}
& \textsf{DCREL} & 0.958 & 457.1 & 0.938 & 457.1 & 0.968 & 457.1 & 0.954 & 457.2 & 0.950 & 457.2 & 0.958 & 6.629 & 68.9 \\
& \textsf{SSMEL} & 0.942 & 463.2 & 0.934 & 462.8 & 0.956 & 462.4 & 0.960 & 464.0 & 0.950 & 463.1 & 0.952 & 6.909 & 129.3 \\
& \textsf{CRR} & 0.966 & 517.3 & 0.922 & 516.8 & 0.972 & 516.1 & 0.958 & 514.8 & 0.942 & 515.1 & 0.952 & 8.616 & 12.0 \\
\multirow{3}{*}{800}
& \textsf{DCREL} & 0.964 & 322.7 & 0.960 & 322.9 & 0.950 & 322.8 & 0.932 & 322.7 & 0.944 & 322.7 & 0.954 & 3.436 & 100.6 \\
& \textsf{SSMEL} & 0.950 & 328.1 & 0.960 & 328.1 & 0.948 & 328.5 & 0.930 & 327.8 & 0.948 & 328.4 & 0.938 & 3.621 & 203.5 \\
& \textsf{CRR} & 0.942 & 365.0 & 0.954 & 363.9 & 0.946 & 364.3 & 0.920 & 364.9 & 0.950 & 363.9 & 0.932 & 4.499 & 22.0 \\
\cmidrule(lr){1-15}
&&\multicolumn{12}{c}{Case VI}\\
\multirow{3}{*}{200}
& \textsf{DCREL} & 0.954 & 424.9 & 0.950 & 424.8 & 0.938 & 424.7 & 0.960 & 425.0 & 0.944 & 424.9 & 0.962 & 5.923 & 52.9 \\
& \textsf{SSMEL} & 0.952 & 429.3 & 0.944 & 430.2 & 0.938 & 430.2 & 0.950 & 428.6 & 0.948 & 429.5 & 0.944 & 6.221 & 98.1 \\
& \textsf{CRR} & 0.954 & 465.3 & 0.938 & 465.4 & 0.934 & 468.3 & 0.956 & 468.3 & 0.944 & 467.9 & 0.944 & 7.394 & 4.4 \\
\multirow{3}{*}{400}
& \textsf{DCREL} & 0.952 & 300.1 & 0.956 & 300.2 & 0.948 & 300.0 & 0.936 & 300.0 & 0.962 & 300.0 & 0.948 & 2.923 & 80.0 \\
& \textsf{SSMEL} & 0.950 & 303.7 & 0.952 & 304.2 & 0.948 & 304.2 & 0.934 & 304.9 & 0.952 & 303.8 & 0.936 & 3.035 & 174.4 \\
& \textsf{CRR} & 0.948 & 330.7 & 0.944 & 329.0 & 0.954 & 330.2 & 0.936 & 331.4 & 0.958 & 330.5 & 0.942 & 3.618 & 9.5 \\
\multirow{3}{*}{800}
& \textsf{DCREL} & 0.938 & 211.8 & 0.954 & 211.7 & 0.948 & 211.8 & 0.952 & 211.8 & 0.952 & 211.8 & 0.960 & 1.448 & 113.0 \\
& \textsf{SSMEL} & 0.932 & 215.6 & 0.954 & 215.1 & 0.948 & 215.2 & 0.950 & 215.2 & 0.946 & 215.6 & 0.954 & 1.520 & 271.2 \\
& \textsf{CRR} & 0.938 & 233.4 & 0.946 & 233.5 & 0.952 & 233.9 & 0.950 & 232.2 & 0.934 & 232.1 & 0.950 & 1.799 & 18.3 \\
\bottomrule
\end{tabular}}
\end{table}

First, in both cases the coverage probabilities of all three methods stay close to the nominal level $0.95$ across all values of $K$, while the average lengths and the MSEs decrease steadily as $K$ grows, confirming the scalability of the distributed procedure as the total sample size increases from about $90{,}000$ to $360{,}000$. Second, the proposed DCREL method attains the shortest intervals and the smallest MSEs at all cases. For example, in Case~V with $K=200$, the average length of the DCREL is $647.5$, compared with $653.7$ for SSMEL and $730.8$ for CRR, and its MSE is $13.603$, compared with $14.093$ and $17.449$. Moreover, the advantage persists in the heavy-tailed Case~VI, where the CRR intervals are about $10\%$ longer than those of DCREL. In terms of computing time, CRR is the fastest and SSMEL the slowest. Although DCREL is slower than CRR at every $K$, its computing time grows much more slowly as $K$ increases from $K=200$ to $K=800$. The computing time of DCREL rises from $44.9$ to $100.6$ seconds in Case~V and from $52.9$ to $113.0$ seconds in Case~VI, whereas that of CRR rises from $5.3$ to $22.0$ seconds and from $4.4$ to $18.3$ seconds. Thus the CRR time grows by a factor of about four, while the DCREL time only about doubles. Consequently, the relative advantage of CRR shrinks as $K$ grows, and DCREL remains below two minutes even for $K=800$, which reflects the computation-friendly nature of the distributed procedure that avoids pooling the growing full sample.

Overall, under the homogeneous setting (Example~1), DCREL is comparable to the competitors and its advantage is not pronounced, while under the heterogeneous structures (Example~2) it attains the shortest intervals and the smallest MSEs at all cases with a slower growth of computing time. The proposed distributed method is therefore particularly advantageous for heterogeneously distributed data.

\section{Application to Mortgage Data}\label{sect.application}

We apply the proposed procedure to the 2023 New Jersey loan-level data from the Home Mortgage Disclosure Act (HMDA), published by the Federal Financial Institutions Examination Council (FFIEC) and the Consumer Financial Protection Bureau (CFPB). The data is available at the FFIEC HMDA platform\footnote{\url{https://ffiec.cfpb.gov/data-publication/one-year-national-loan-level-dataset/2023}}. The HMDA requires covered financial institutions to report detailed information on every mortgage application. Since 2018, the public data have also included the interest rate of originated loans, in addition to loan-level characteristics such as the loan amount, the applicant income, the loan-to-value (LTV) ratio and the debt-to-income (DTI) ratio. These data are widely used to study mortgage pricing (e.g., \citet{BhuttaRingo2024}). We extract the applications of the state of New Jersey with action ``loan originated'', which gives $139{,}107$ records reported by $806$ lending institutions. Records with missing or exempt values are removed, the coarse DTI ranges are converted to their midpoints, and the loan amount and income are log-transformed. Institutions with fewer than $30$ loans or without within-institution variation in some covariate are also dropped. The final sample consists of $N=108{,}185$ loans held by $K=248$ institutions, and we take the interest rate (in percent) as the response ($\mathrm{y}$) and construct the covariates from the logarithm of the loan amount ($\mathrm{x}_1$), the logarithm of the applicant income (in thousands of dollars) ($\mathrm{x}_2$), the LTV ratio (in percent) ($\mathrm{x}_3$) and the DTI ratio (in percent) ($\mathrm{x}_4$).

\begin{figure}[t]
\centering
\begin{minipage}[t]{0.24\textwidth}
\centering
\includegraphics[width=\linewidth]{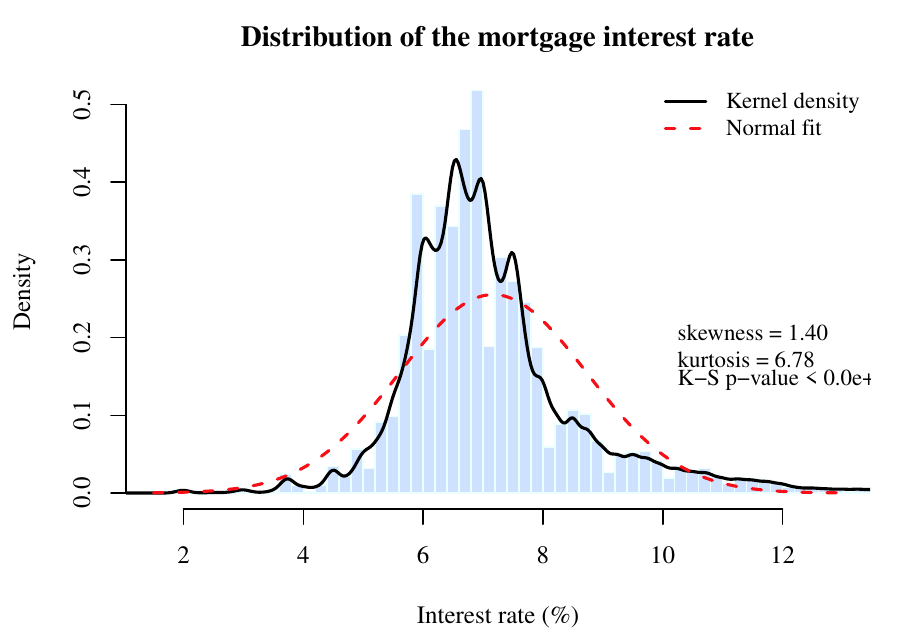}\\
{\small (a) Distribution of the interest rate}
\end{minipage}\hfill
\begin{minipage}[t]{0.24\textwidth}
\centering
\includegraphics[width=\linewidth]{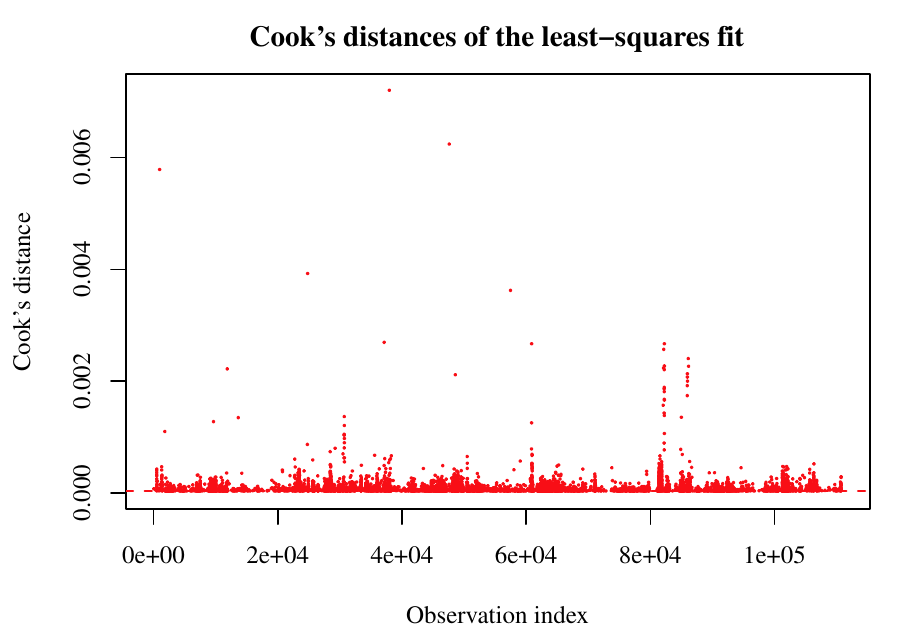}\\
{\small (b) Cook's distances of the least-squares fit}
\end{minipage}\hfill
\begin{minipage}[t]{0.24\textwidth}
\centering
\includegraphics[width=\linewidth]{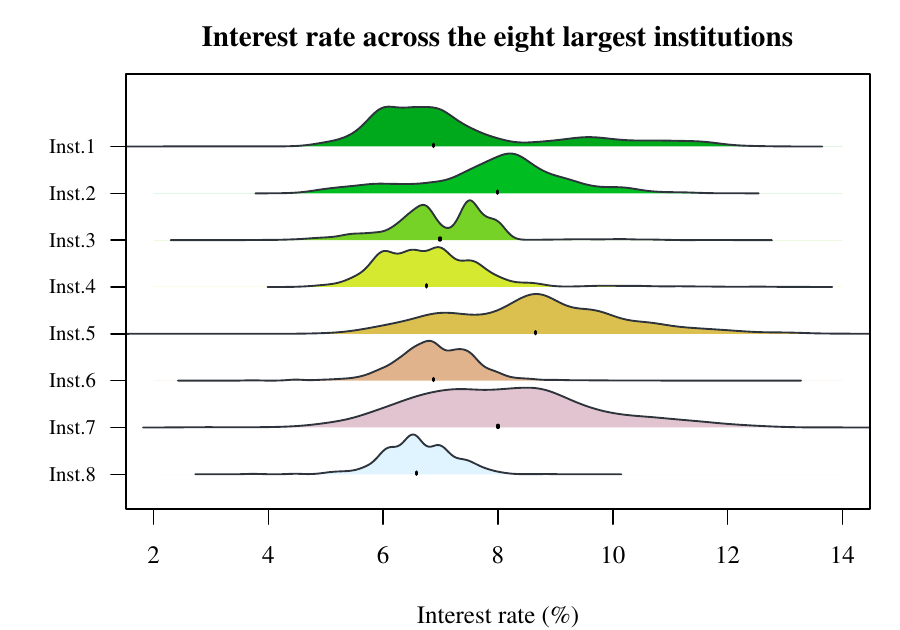}\\
{\small (c) Interest rate across the eight largest institutions}
\end{minipage}\hfill
\begin{minipage}[t]{0.24\textwidth}
\centering
\includegraphics[width=\linewidth]{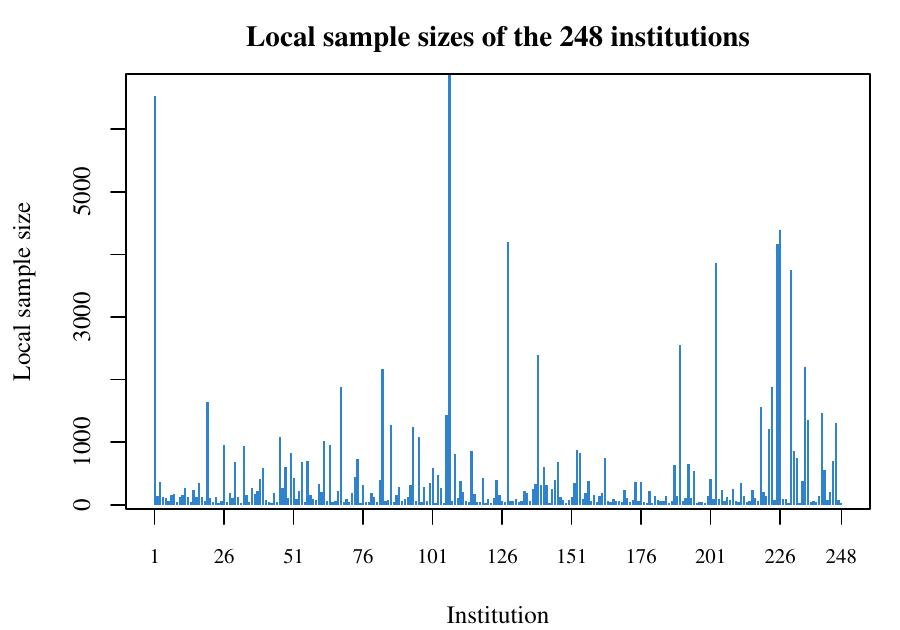}\\
{\small (d) Local sample sizes of the 248 institutions}
\end{minipage}
\caption{Descriptive analysis of the 2023 New Jersey HMDA data.}
\label{fig:app-dist}
\end{figure}

Figure~\ref{fig:app-dist} (a) displays the histogram and the kernel density estimate of the interest rate together with a normal fit. The sample skewness is $1.40$ and the kurtosis is $6.78$, and the Kolmogorov--Smirnov test rejects normality at any conventional level ($p<2.2\times10^{-16}$). Thus, the distribution is markedly right-skewed and heavy-tailed. Panel (b) displays the Cook's distances of a least-squares fit of the four covariates, where about $7.2\%$ of the observations exceed the conventional threshold $4/N$, reflecting the heavy-tailed and non-normal response again and further supporting the use of robust rank-based methods.
Panel (c) gives the ridgeline plots (kernel density estimates) of $\mathrm{y}$ across the eight largest institutions, showing that the location and shape of the rate distribution differ substantially across institutions.
 Panel (d) shows the local sample sizes of all the $248$ institutions, and the institutions are highly unbalanced, with $n_k$ ranging from $30$ to $6{,}878$.

We use the Epanechnikov kernel with bandwidth $h=1.316$, the residual standard deviation of a pilot least-squares fit. The covariates are standardized so that each coefficient measures the effect of a one-standard-deviation increase in its corresponding covariate. Table~\ref{tab:app-results} reports the point estimates and $95\%$ confidence intervals of the three methods. All three methods agree on the signs of the coefficients, as the interest rate decreases with the loan amount and increases with income, LTV and DTI, which is consistent with the pricing of mortgage risk. Moreover, the $95\%$ confidence intervals of the four coefficients do not contain zero, indicating the four covariates all have non-negligible effects on the interest rate at the $5\%$ level.
This agrees with the mortgage underwriting practice in which the loan-to-value ratio and the debt-to-income ratio are the two standard risk factors used to price loans, because borrowers with higher LTV or DTI ratios are more likely to default and are therefore charged higher rates (see, e.g., \citealp{AveryCannerCook2005,BhuttaRingo2024}), while the loan amount and the applicant income capture the size of the loan and the repayment capacity of the borrower, both of which are important determinants of the mortgage rate.
The DCREL and CRR point estimates are close to each other, while the SSMEL estimates are somewhat attenuated, reflecting the sensitivity of the block-mean construction to the severe across-institution heterogeneity. The DCREL intervals are shorter than the CRR intervals for all four parameters, about $5\%$ shorter for the loan-amount effect, $9\%$ for the income effect, $18\%$ for the LTV effect and $15\%$ for the DTI effect, and the SSMEL intervals are the widest. The computing times of the three methods on a single machine are about $129$, $222$ and $1$ seconds, respectively, so the proposed method attains shorter intervals with a moderate computing cost and without pooling any raw record across institutions.

\begin{table}[htbp]
\centering
\caption{Point estimates and $95\%$ confidence intervals for the 2023 New Jersey HMDA data.}
\label{tab:app-results}
\scriptsize
\setlength{\tabcolsep}{3pt}
\resizebox{\textwidth}{!}{%
\begin{tabular}{l ccc ccc ccc}
\toprule
& \multicolumn{3}{c}{DCREL}
& \multicolumn{3}{c}{SSMEL}
& \multicolumn{3}{c}{CRR}\\
\cmidrule(lr){2-4}\cmidrule(lr){5-7}\cmidrule(lr){8-10}
Covariate & Est. & 95\% CI & Len. & Est. & 95\% CI & Len. & Est. & 95\% CI & Len.\\
\midrule
$\mathrm{x}_1$ & $-0.773$ & $[-0.786,-0.760]$ & $0.025$
& $-0.442$ & $[-0.523,-0.367]$ & $0.155$
& $-0.935$ & $[-0.948,-0.922]$ & $0.027$\\
$\mathrm{x}_2$ & $0.430$ & $[0.420,0.440]$ & $0.020$
& $0.255$ & $[0.197,0.303]$ & $0.106$
& $0.531$ & $[0.520,0.542]$ & $0.022$\\
$\mathrm{x}_3$ & $0.098$ & $[0.091,0.104]$ & $0.013$
& $0.083$ & $[0.062,0.105]$ & $0.043$
& $0.161$ & $[0.154,0.169]$ & $0.016$\\
$\mathrm{x}_4$& $0.200$ & $[0.193,0.206]$ & $0.013$
& $0.119$ & $[0.097,0.140]$ & $0.043$
& $0.274$ & $[0.266,0.282]$ & $0.016$\\
\bottomrule
\end{tabular}}
\end{table}

\begin{figure}[t]
\centering
\includegraphics[width=0.95\textwidth]{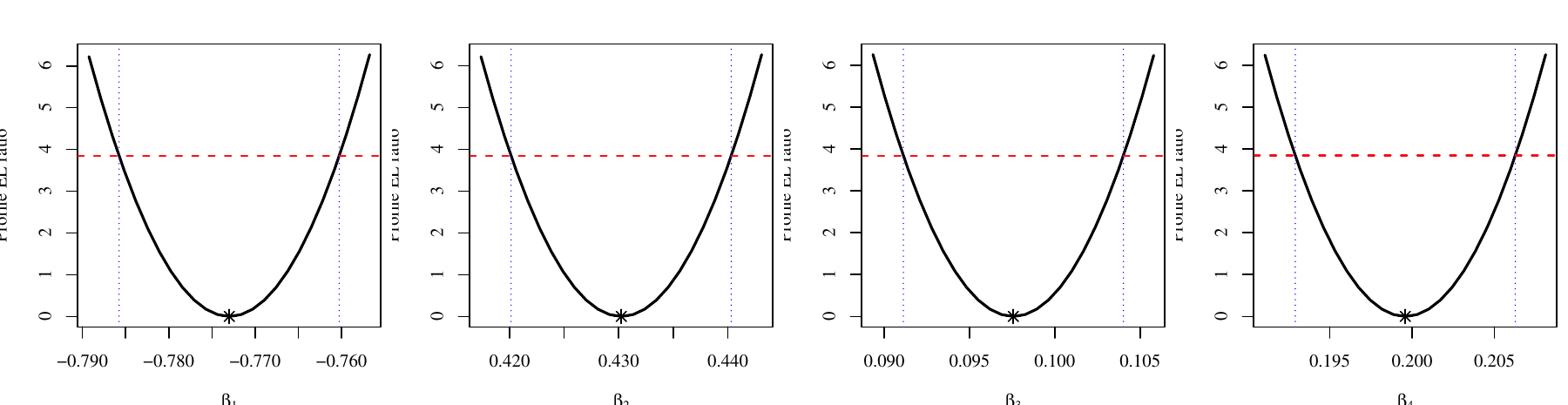}
\caption{Profile empirical log-likelihood ratio of the DCREL method against each coefficient, with the $\chi^2_1(0.95)=3.84$ cutoff (red dashed line) and the endpoints of the corresponding $95\%$ interval (blue dotted lines).}
\label{fig:app-elratio}
\end{figure}

We further examine the shape of the empirical likelihood intervals. Figure~\ref{fig:app-elratio} plots the profile empirical log-likelihood ratio of the DCREL method against each coefficient, together with the $95\%$ cutoff $3.84$. The intersections of the profile curve with the cutoff reproduce the DCREL intervals in Table~\ref{tab:app-results}, and the visibly different curvatures on the two sides of the point estimate reflect the data-driven shape of the empirical likelihood intervals.

\begin{figure}[t]
\centering
\setlength{\tabcolsep}{1pt}
\begin{tabular}{lcccccc}
\includegraphics[width=0.14\textwidth]{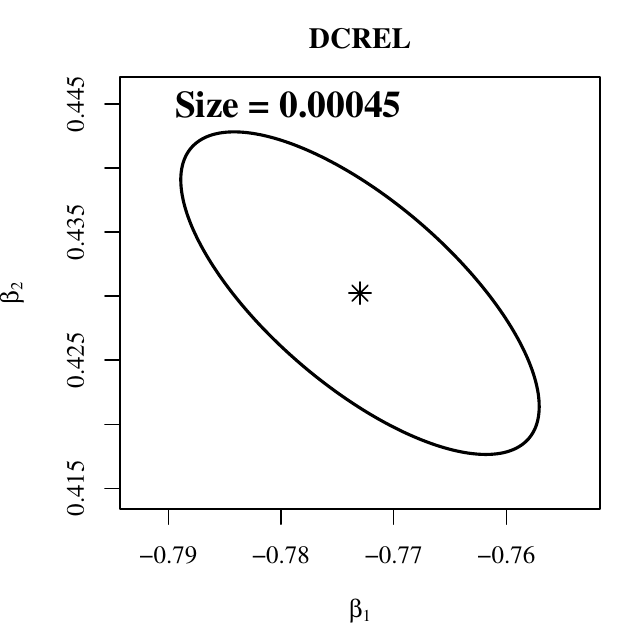} & \includegraphics[width=0.14\textwidth]{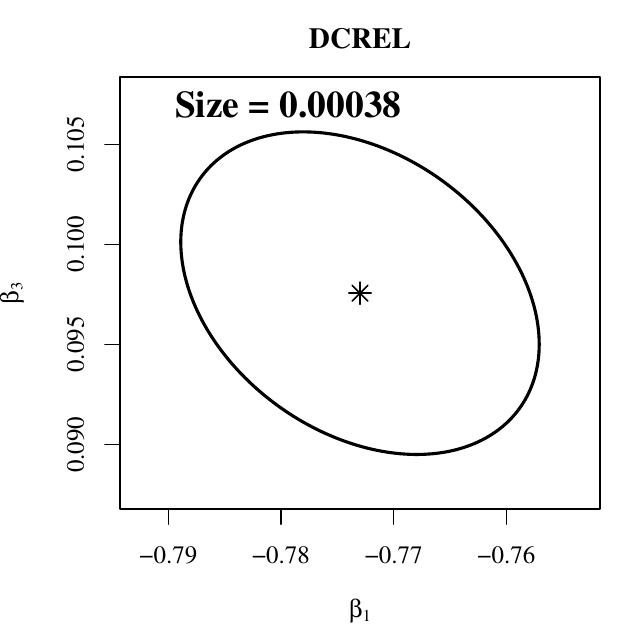} & \includegraphics[width=0.14\textwidth]{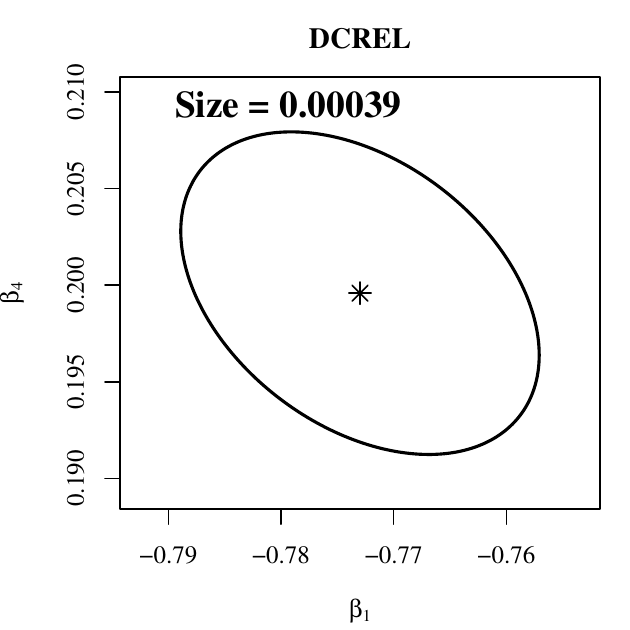} & \includegraphics[width=0.14\textwidth]{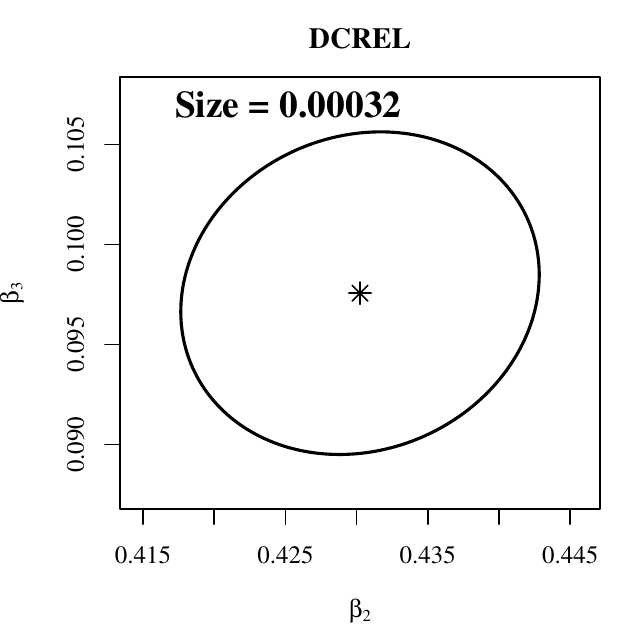} & \includegraphics[width=0.14\textwidth]{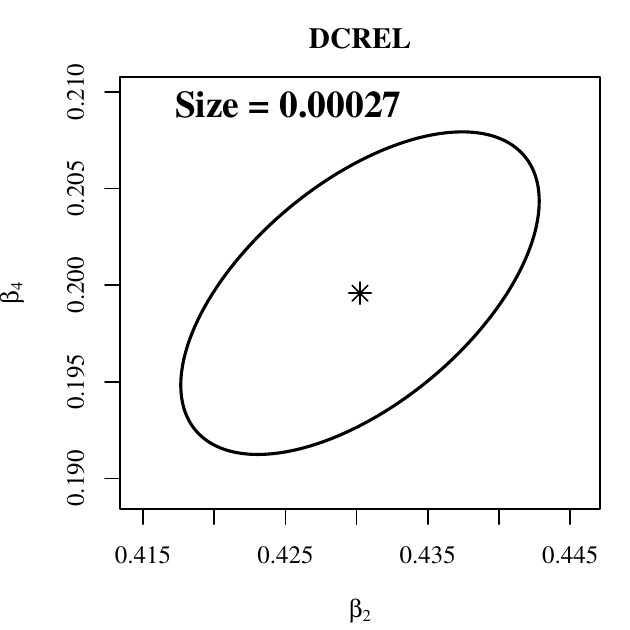} & \includegraphics[width=0.14\textwidth]{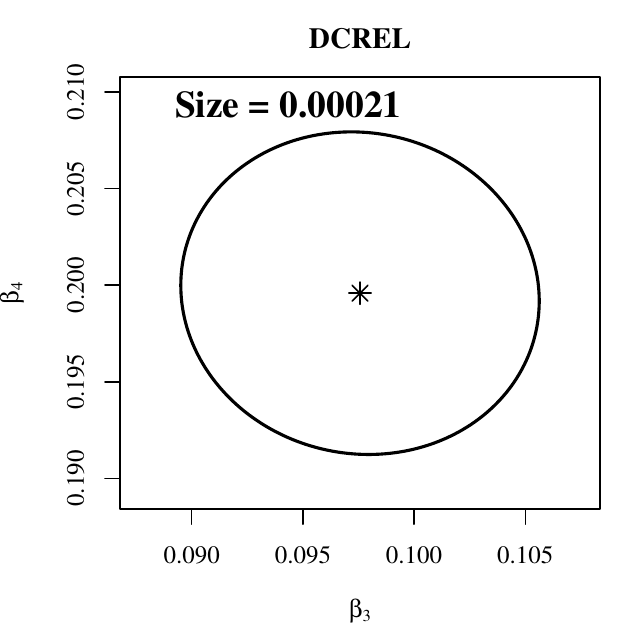}\\
 \includegraphics[width=0.14\textwidth]{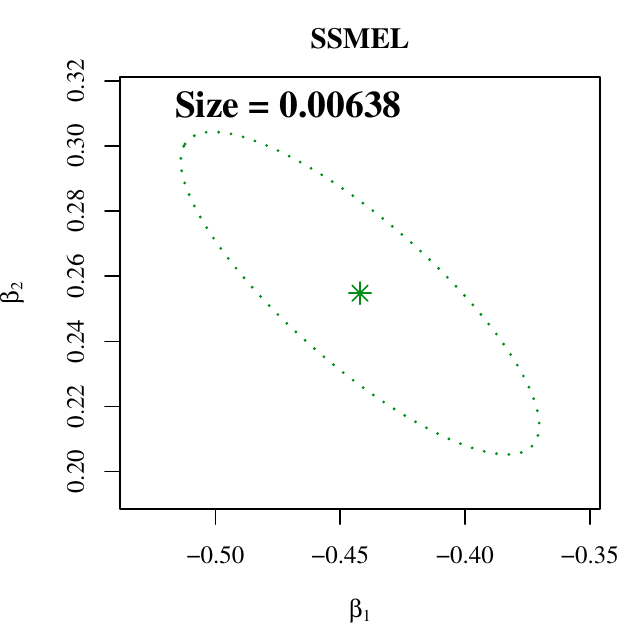} & \includegraphics[width=0.14\textwidth]{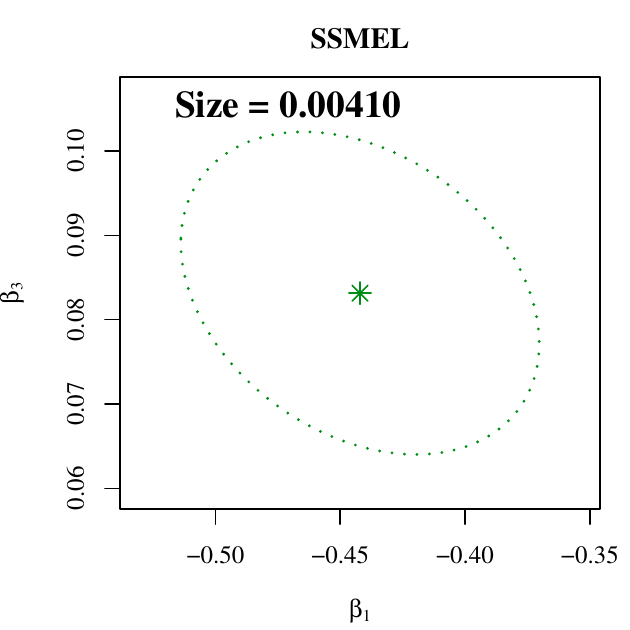} & \includegraphics[width=0.14\textwidth]{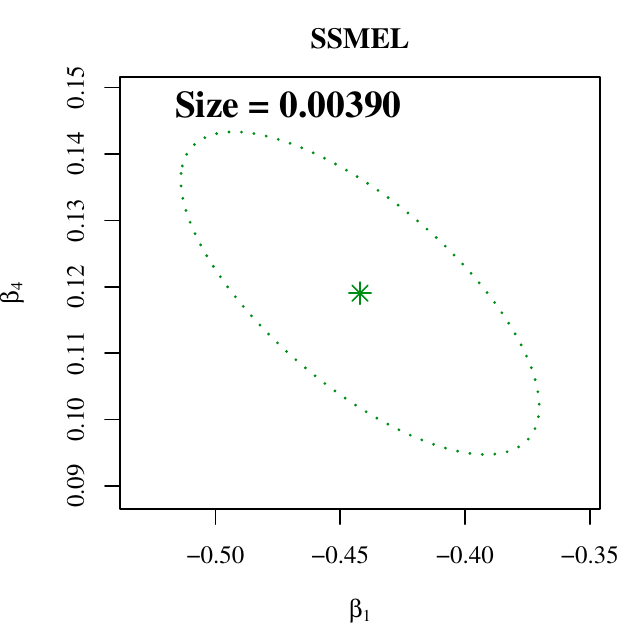} & \includegraphics[width=0.14\textwidth]{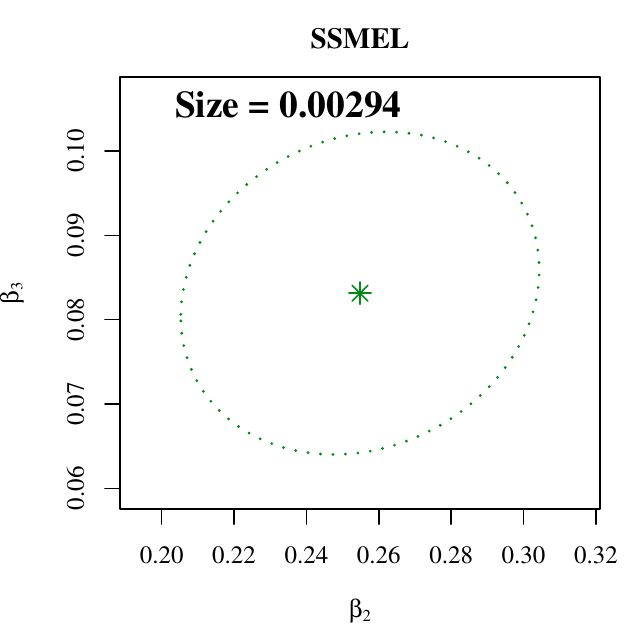} & \includegraphics[width=0.14\textwidth]{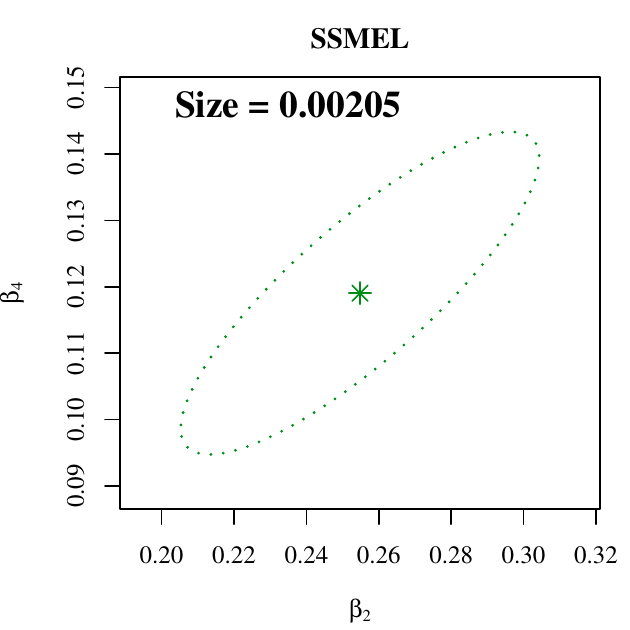} & \includegraphics[width=0.14\textwidth]{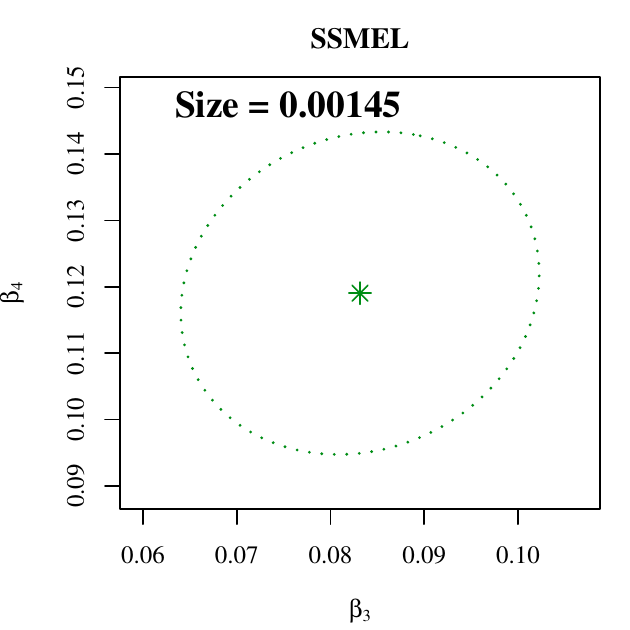}\\
 \includegraphics[width=0.14\textwidth]{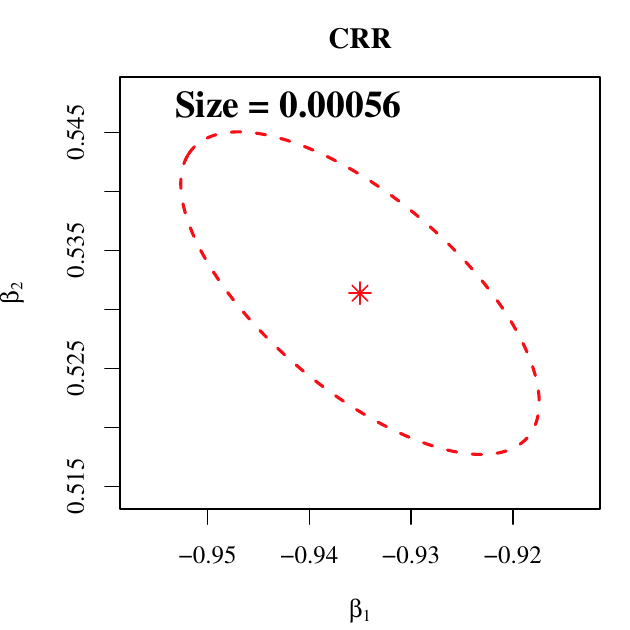} & \includegraphics[width=0.14\textwidth]{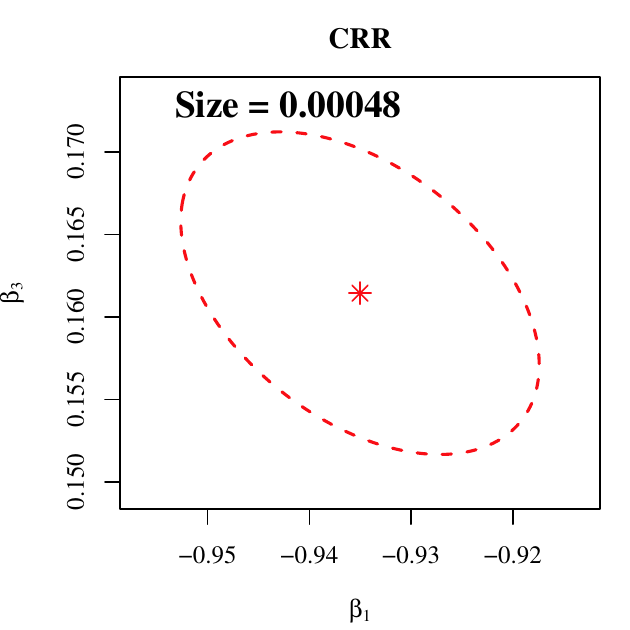} & \includegraphics[width=0.14\textwidth]{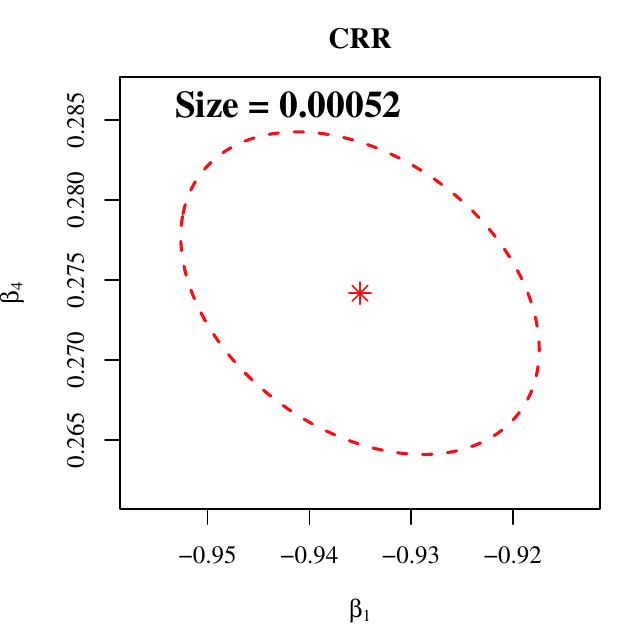} & \includegraphics[width=0.14\textwidth]{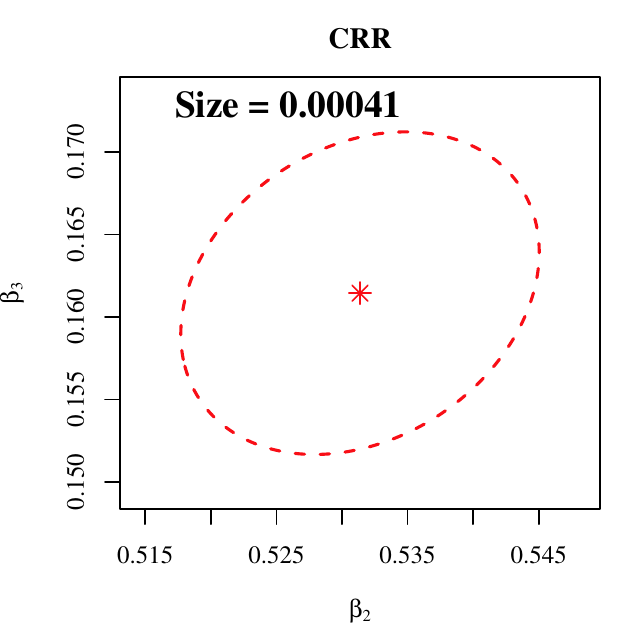} & \includegraphics[width=0.14\textwidth]{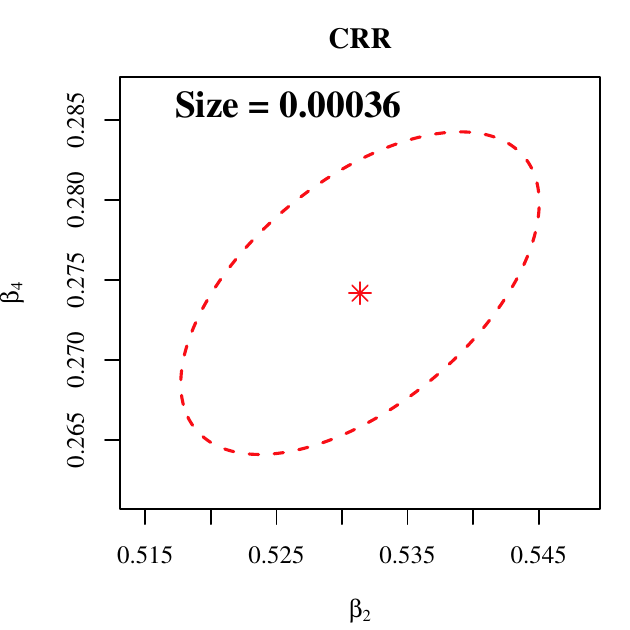} & \includegraphics[width=0.14\textwidth]{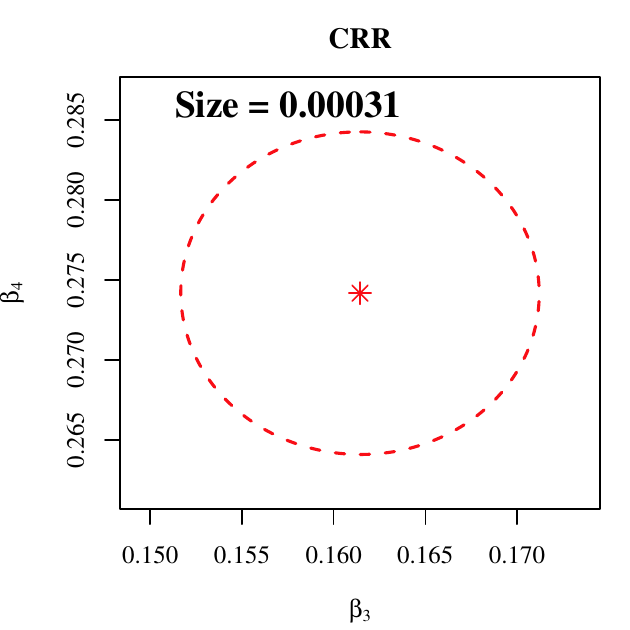}\\
\end{tabular}
\caption{Two-dimensional $95\%$ confidence regions for the six pairs of coefficients under the three methods.}
\label{fig:app-region}
\end{figure}

Figure~\ref{fig:app-region} presents the two-dimensional $95\%$ confidence regions for the six pairs of coefficients under the three methods, where each region is centered at the corresponding point estimate (marked by a star) and its size is annotated in the panel. The DCREL region has the smallest size for every pair of coefficients, about $15\%$ to $28\%$ smaller than that of CRR and four to ten times smaller than that of SSMEL, which is consistent with the shortest one-dimensional intervals in Table~\ref{tab:app-results} and confirms the higher precision of the proposed method.

\section{Conclusion and Discussion}\label{sect.conclusion}

We developed a distributed jackknife empirical likelihood method for convoluted rank regression. Using within-machine pairs and local pseudo-values, it avoids cross-machine pair formation and raw-data transfer, while sample-size-weighted gradient corrections and aggregated summaries support multiplier updates, coefficient estimation and profile computation. Under regularity and bounded-heterogeneity conditions, geometric contraction makes the multiplier error negligible after logarithmically many rounds, the normal approximation characterizes estimation uncertainty, and the Wilks limits calibrate the full coefficient vector and its subvectors without estimating the error density or sandwich covariance. Simulations show performance comparable to CRR under homogeneous sampling and shorter intervals in heterogeneous settings, with DCREL faster than SSMEL but slower than CRR. The mortgage application with 108,185 loans across 248 institutions yields narrower intervals than the comparators, although interval width alone does not establish superior accuracy in an observational study.

Several extensions merit further study. These include relaxing the bounded-design and balanced-growth assumptions, handling high-dimensional coefficients, within-machine dependence and departures from a common slope, and developing adaptive communication rules combined with secure aggregation.

{\small
\setlength{\itemsep}{0.1em}
\setlength{\parsep}{0pt}
\bibliographystyle{apalike}
\bibliography{ref}

@article{WDS2025,
  author  = {Wang, Qihua and Du, Jinye and Sheng, Ying},
  title   = {Distributed Empirical Likelihood Inference With or Without Byzantine Failures},
  journal = {Statistics and Computing},
  year    = {2025}, volume = {35}, pages = {159},
  doi     = {10.1007/s11222-025-10699-3}
}

@article{JLY19,
title={Communication-Efficient Distributed Statistical Inference},
author={Jordan, M.I. and Lee, J.D. and Yang, Y.},
journal={Journal of the American Statistical Association},
volume={114},
number={526},
pages={668--681},
year={2019}
}

@article{Chao2025,
title={Communication-Efficient Pilot Estimation for Non-Randomly Distributed Data in Diverging Dimensions},
author={Chao, Y. and Xia, X. and Zhong, W.},
journal={Journal of Computational and Graphical Statistics},
volume={35},
number={1},
pages={155--172},
year={2026},
doi={10.1080/10618600.2025.2513964}
}

@article{ZSS2023,
  author  = {Zhou, Ling and She, Xichen and Song, Peter X.-K.},
  title   = {Distributed Empirical Likelihood Approach to Integrating Unbalanced Datasets},
  journal = {Statistica Sinica},
  year    = {2023}, volume = {33}, pages = {2209--2231},
  doi     = {10.5705/ss.202020.0330}
}

@article{Cai2025,
  title={Statistical Inference for High‑Dimensional Convoluted Rank Regression},
  author={Cai, L. and Guo, X. and Lian, H. and Zhu, L.},
  journal={Journal of the American Statistical Association},
  volume={120},
  number={552},
  pages={2510--2521},
  year={2025},
}

@article{ZLW21,
  title={Least-Square Approximation
for a Distributed System},
  author={Zhu, X. and Li, F. and Wang, H.},
  journal={ Journal of Computational and Graphical Statistics},
  volume={30},
  pages={ 1004-1018},
  year={2021},
}

@article{CLZ22,
  title={First-order newton-type estimator for distributed estimation and inference},
  author={Chen, X. and Liu, W. and Zhang, Y.},
  journal={Journal of the American Statistical Association},
  volume={117},
  pages={1858--1874},
  year={2022},
}

@article{CZ20,
  title={Quantile regression in big data: a divide and conquer based strategy},
  author={Chen, L. and Zhou,Y.},
  journal={Computational Statistics and Data Analysis},
  volume={114},
  pages={106892},
  year={2020},
}

@article{BDS19,
title={Divide and conquer in non-standard problems and the superefficiency phenomenon},
author={Banerjee, M. and Durot, C. and Sen, B.},
journal={The Annals of Statistics},
volume={47},
pages={720--757},
year={2019}
}

@article{CLW17,
title={Divide and conquer local average regression},
author={Chang, X. and Lin, S. and Wang, Y.},
journal={Electronic Journal of Statistics},
volume={11},
pages={1326--1350},
year={2017}
}

@article{ZDW13,
title={Communication-efficient algorithms for statistical optimization},
author={Zhang, Y. and Duchi, J. and Wainwright, M.},
journal={Journal of Machine Learning Research},
volume={14},
pages={3321--3363},
year={2013}
}

@article{CLZ19,
title={Quantile regression under memory constraint},
author={Chen, X. and Liu, W. and Zhang, Y.},
journal={The Annals of Statistics},
volume={47},
pages={3244--3273},
year={2019}
}

@article{FLC07,
title={Regression analysis for massive datasets},
author={Fan, T. and Lin, D. and Cheng, K.},
journal={Data and Knowledge Engineering},
volume={61},
pages={554--562},
year={2007}
}

@article{WPBLW20,
title={A tuning-free robust and efficient approach to high-dimensional regression},
author={Wang, L. and Peng, B. and Bradic, J. and Li, R. and Wu, Y.},
journal={Journal of the American Statistical Association},
volume={115},
pages={1700--1714},
year={2020}
}

@article{ZWZ24,
title={Sparse convoluted rank regression in high dimensions},
author={Zhou, L. and Wang, B. and Zou, H.},
journal={Journal of the American Statistical Association},
volume={119},
pages={1500--1512},
year={2024}
}

@article{WZ06,
title={Rank-based regression for analysis of repeated measures},
author={Wang, Y-G. and Zhu, M.},
journal={Biometrika},
volume={93},
pages={459--464},
year={2006}
}

@article{Lv2025,
  title={Robust $\ell_{2,0}$-penalized rank regression for high-dimensional group selection},
  author={Lv, J. and Guo, C.},
  journal={Statistics and Computing},
  volume={35},
  number={57},
  year={2025},
}

@article{Owen1988,
  title={Empirical likelihood ratio confidence intervals for a single functional},
  author={Owen, A. B.},
  journal={Biometrika},
  volume={75},
  pages={237--249},
  year={1988}
}

@article{Owen1990,
  title={Empirical likelihood ratio confidence regions},
  author={Owen, A. B.},
  journal={Annals of Statistics},
  volume={18},
  pages={90--120},
  year={1990}
}

@article{Owen1991,
  title={Empirical likelihood for linear models},
  author={Owen, A. B.},
  journal={Annals of Statistics},
  volume={19},
  pages={1725--1747},
  year={1991}
}

@article{LXZZ2023,
  title={Penalized Jackknife Empirical Likelihood in High Dimensions},
  author={Li, Z. and Xu, J. and Zhao, N. and Zhou, W.},
  journal={Statistica Sinica},
  volume={33},
  pages={1219--1232},
  year={2023},
}

@article{chen2026,
  title={A novel approach of empirical likelihood with massive data},
  author={Chen, X. and Liu, Y. and Yang, W.},
  journal={Science China Mathematics},
  volume={69},
  pages={2161--2180},
  year={2026},
}

@article{JYZ2009,
  title={Jackknife empirical likelihood},
  author={Jing, B. and Yuan, J. and Zhou, W.},
  journal={Journal of the American Statistical Association},
  volume={104},
  pages={1224--1232},
  year={2009}
}

@article{FHL2023,
  title={Robust penalized empirical likelihood in high dimensional longitudinal data analysis},
  author={Fu, L. and Hu, S. and Li, J.},
  journal={Journal of Statistical Planning and Inference},
  volume={228},
  pages={11--22},
  year={2023},
  doi={10.1016/j.jspi.2023.06.002}
}

@article{XZF2019,
  title={Variable selection in generalized estimating equations via empirical likelihood and Gaussian pseudo-likelihood},
  author={Xu, J. and Zhang, J. and Fu, L.},
  journal={Communications in Statistics -- Simulation and Computation},
  volume={48},
  number={4},
  pages={1239--1250},
  year={2019},
  doi={10.1080/03610918.2017.1408825}
}

@article{FuWang2018,
  title={Variable selection in rank regression for analyzing longitudinal data},
  author={Fu, L. and Wang, Y.-G.},
  journal={Statistical Methods in Medical Research},
  volume={27},
  number={8},
  pages={2447--2458},
  year={2018},
  doi={10.1177/0962280216681347}
}

@article{Jiang2025,
  title={Robust model averaging prediction of longitudinal response with ultrahigh-dimensional covariates},
  author={Jiang, B. and Lv, J. and Li, J. and Cheng, M.-Y.},
  journal={Journal of the Royal Statistical Society Series B: Statistical Methodology},
  volume={87},
  number={2},
  pages={337--361},
  year={2025},
  doi={10.1093/jrsssb/qkae094}
}

@article{YLL2021,
  title={Empirical likelihood inference for rank regression with doubly truncated data},
  author={Yuan, X. and Li, H. and Liu, T.},
  journal={AStA Advances in Statistical Analysis},
  volume={105},
  number={1},
  pages={25--73},
  year={2021},
  doi={10.1007/s10182-020-00374-5}
}

@article{BhuttaRingo2024,
  author  = {Bhutta, Neil and Ringo, Daniel},
  title   = {Searching for Approval},
  journal = {Econometrica},
  year    = {2024}, volume = {92}, number = {5}, pages = {1587--1619},
  doi     = {10.3982/ECTA20545}
}

@article{AveryCannerCook2005,
  author  = {Avery, Robert B. and Canner, Glenn B. and Cook, Robert E.},
  title   = {New Information Reported Under {HMDA} and Its Application in Fair Lending Enforcement},
  journal = {Federal Reserve Bulletin},
  year    = {2005}, volume = {91}, number = {3}, pages = {344--394}
}
}
 % Close the existing blue group opened before the distributed statistic.
\end{document}